\documentclass[a4paper]{amsart}

\usepackage{amsmath,amssymb,amsthm,amsfonts}
\usepackage{libertine}
\usepackage{libertinust1math}
\usepackage[utf8]{inputenc} 
\usepackage{enumitem}
\usepackage[numbers]{natbib}
\usepackage{tikz-cd}
\usepackage[hidelinks]{hyperref}
\usepackage{appendix}
\usepackage{mathtools}
\usepackage{zref-clever}
\zcsetup{cap=true}
\usepackage{quiver}
\usepackage{stmaryrd}
\usepackage{ebproof}
\usepackage{verbatim}
\allowdisplaybreaks
\usepackage[colorinlistoftodos]{todonotes}

\DeclareSymbolFont{bbold}{U}{bbold}{m}{n}
\DeclareSymbolFontAlphabet{\mds}{bbold}
\tikzcdset{pullback/.style = {"\lrcorner"{anchor = center, pos = 0.125}, draw = none}}
\tikzcdset{pushout/.style = {"\lrcorner"{anchor=center, pos=0.125, rotate=180}, draw=none, from=2-2, to=1-1}}

\newtheorem{theorem}{Theorem}[section]
\newtheorem*{thm}{Theorem}
\newtheorem{lemma}[theorem]{Lemma}
\newtheorem{corollary}[theorem]{Corollary}
\newtheorem{proposition}[theorem]{Proposition}

\theoremstyle{definition}
\newtheorem{example}[theorem]{Example}
\newtheorem{definition}[theorem]{Definition}
\newtheorem{remark}[theorem]{Remark}
\newtheorem{recollection}[theorem]{Recollection}

\newtheorem{construction}[theorem]{Construction}

\AddToHook{env/lemma/begin}{\zcsetup{countertype={theorem=lemma}}}
\AddToHook{env/construction/begin}{\zcsetup{countertype={theorem=construction}}}
\AddToHook{env/corollary/begin}{\zcsetup{countertype={theorem=corollary}}}
\AddToHook{env/proposition/begin}{\zcsetup{countertype={theorem=proposition}}}
\AddToHook{env/definition/begin}{\zcsetup{countertype={theorem=definition}}}
\AddToHook{env/example/begin}{\zcsetup{countertype={theorem=example}}}
\AddToHook{env/remark/begin}{\zcsetup{countertype={theorem=remark}}}
\AddToHook{env/notation/begin}{\zcsetup{countertype={theorem=notation}}}
\AddToHook{env/recollection/begin}{\zcsetup{countertype={theorem=recollection}}}

\zcLanguageSetup{english}{
  type = construction,
    Name-sg = Construction,
    name-sg = construction,
    Name-pl = Constructions,
    name-pl = constructions,
}

\newcommand{\mc}[1]{\mathcal{#1}}
\newcommand{\mb}[1]{\mathbf{#1}}
\newcommand{\mbb}[1]{\mathbb{#1}}

\newcommand{\rg}[1]{\operatorname{\mc O}_{#1}}

\newcommand{\mr}[1]{\mathrm{#1}}

\newcommand{\ms}[1]{\mathsf{#1}}
\newcommand{\Ind}{\mathrm{Ind}}

\newcommand{\Pro}{\mathbf{Pro}}

\newcommand{\Set}{\mb{Set}}
\newcommand{\Prof}{\mb{Prof}}
\newcommand{\Extr}{\mb{Extr}}

\newcommand{\Hom}{\operatorname{Hom}}

\newcommand{\Fin}{\mb{Fin}}

\newcommand{\sub}{\mr{Sub}}

\newcommand{\BA}{\mb{BA}}

\newcommand{\sh}{\mb{Sh}}
\newcommand{\psh}{\mb{Psh}}

\newcommand{\op}{^{\mathrm{op}}}

\newcommand{\inv}{^{\mathrm{-1}}}
\newcommand{\pf}[1]{\widehat{#1}}
\newcommand{\qsi}[1]{\widetilde{#1}}

\newcommand{\geo}[1]{\left|#1\right|}

\newcommand{\set}[1]{\{\,#1\,\}}

\newcommand{\pair}[1]{\left\langle#1\right\rangle}
\newcommand{\id}{\mathrm{id}}
\newcommand{\ev}{\mathrm{ev}}

\newcommand{\nt}{\Rightarrow}
\newcommand{\scomp}[2]{\{\,#1\mid#2\,\}}
\newcommand{\yon}{\mathtt{y}}
\newcommand{\surj}{\twoheadrightarrow}

\newcommand{\hook}{\hookrightarrow}

\newcommand{\im}{\operatorname{Im}}

\newcommand{\et}{^{\text{\'et}}}

\newcommand{\N}{\mbb N}

\newcommand{\emp}{\emptyset}

\newcommand{\Cat}{\mb{Cat}}

\newcommand{\Mod}{\mb{Mod}}

\newcommand{\uv}[1]{\underline{#1}}

\newcommand{\spec}{\operatorname{\ms{Spec}}}

\newcommand{\lan}{\ms{lan}}

\DeclareFontFamily{U}{dmjhira}{}
\DeclareFontShape{U}{dmjhira}{m}{n}{ <-> dmjhira }{}
\DeclareRobustCommand{\yon}{\text{\usefont{U}{dmjhira}{m}{n}\symbol{"48}}}

\newcommand{\Comp}{\mb{Comp}}

\newcommand{\up}{^\#}

\newcommand{\pro}{_{\mr{pro}}}

\newcommand{\Tot}{\operatorname{Tot}}

\newcommand{\Ex}{\operatorname{Ex}}

\newcommand{\f}{\varphi}
\newcommand{\p}{\psi}

\newcommand{\Fun}{\mr{Fun}}
\newcommand{\Gal}{\mb{Gal}}
\newcommand{\acyc}{^{\mr{acyc}}}

\newcommand{\cnv}{\mathrm{C}_\cha}

\newcommand{\Cond}{\mb{Cond}}

\newcommand{\lex}{^{\mr{lex}}}
\newcommand{\lext}{^{\mr{lex},+}}
\newcommand{\reg}{^{\mr{reg}}}
\newcommand{\coh}{^{\mr{coh}}}
\newcommand{\hyp}{^{\mr{hyp}}}
\newcommand{\cont}{^{\mr{cts}}}
\newcommand{\post}{^{\mr{post}}}
\newcommand{\cha}{\bullet}

\newcommand{\Ani}{\mb{Ani}}

\makeatletter
\newcommand{\ct@}[2]{%
  \vtop{\m@th\ialign{##\cr
    \hfil$#1\operator@font lim$\hfil\cr
    \noalign{\nointerlineskip\kern1.5\ex@}#2\cr
    \noalign{\nointerlineskip\kern-\ex@}\cr}}%
}
\newcommand{\ct}{%
  \mathop{\mathpalette\ct@{\rightarrowfill@\textstyle}}\nmlimits@
}
\makeatother
\makeatletter
\newcommand{\lt@}[2]{%
  \vtop{\m@th\ialign{##\cr
    \hfil$#1\operator@font lim$\hfil\cr
    \noalign{\nointerlineskip\kern1.5\ex@}#2\cr
    \noalign{\nointerlineskip\kern-\ex@}\cr}}%
}
\newcommand{\lt}{%
  \mathop{\mathpalette\lt@{\leftarrowfill@\textstyle}}\nmlimits@
}
\makeatother

\title{Conceptual completeness and exodromy}
\author{Catrin Mair}
\address{
Catrin \textsc{Mair} \newline
Universität Münster \newline
Einsteinstrasse 62, 48149 Münster, Germany \newline
\href{mailto:catrin.mair@uni-muenster.de}{\sf catrin.mair@uni-muenster.de}
}

\author{Lingyuan Ye}
\address{
Lingyuan \textsc{Ye} \newline
Department of Computer Science and Technology\newline
University of Cambridge\newline
Cambridge, UK\newline
\href{mailto:ye.lingyuan.ac@gmail.com}{\sf ye.lingyuan.ac@gmail.com}
}

\begin{document}

\begin{abstract}
  In this paper, we prove exodromy theorems for both lextensive and bounded positively coherent $\infty$-categories using the framework of condensed mathematics. This extends reconstruction results on \emph{Conceptual Completeness} in categorical logic and \emph{Exodromy} in algebraic geometry. We generalise to a wider class of defining sites and to the higher categorical setting.
\end{abstract}
\maketitle              
\setcounter{tocdepth}{1}
\tableofcontents

\section{Introduction}\label{sec:intro}

The main aim of this paper is to bring us closer to a unifying account of various reconstruction theorems in both algebraic geometry and categorical logic. A common theme of these reconstruction theorems is that geometric or logical objects, both concretely realised as \emph{sheaves} over a scheme or over a syntactic site, can be reconstructed from a collection of \emph{points} equipped with additional topological data. We first give a brief overview of the main examples in algebraic geometry and logic.

\subsection{A review of reconstruction theorems in algebraic geometry and logic}

\subsubsection{Grothendieck's Galois theory and its extensions}\label{subsubsec:grothendieckGalois}

The starting point of this type of reconstruction theorem in algebraic geometry arguably started from Grothendieck's Galois theory~\cite{10.1007/BFb0058661}:
for a connected scheme $X$ with a chosen geometric point $\widebar{x}\rightarrow X$, the category of finite étale covers over $X$ is equivalent to the category of finite sets with a continuous action of the étale fundamental group $\hat{\pi}_1\et(X,\widebar{x})$, which is a profinite group.
These \emph{representations} of the profinite fundamental group identify with \emph{lisse sheaves} in the \'etale topos over $X$ (e.g.,~\citet[Prop.~6.16]{Milne2014}). In other words, the étale fundamental group parametrises lisse objects via its $\Fin$-valued representations, where $\Fin$ is the category of finite sets. The $\infty$-categorical version of this \emph{monodromy} theorem, which holds true for an arbitrary scheme $X$, states that there is an equivalence between lisse objects in the $\infty$-topos of \'etale sheaves over $X$ and functors from the \emph{profinite \'etale shape} of $X$ to the $\infty$-category $\Ani_{\pi}$ of \emph{$\pi$-finite anima}; compare~\citet[Prop.~4.4.18]{barwick2018exodromy}. Such a statement is true in a more general context, and has a non-profinite version: For every $\infty$-topos $T$, there is a fully faithful functor of $\infty$-categories
$$\Pro(\Cat_\infty)(\Pi_{\infty}(T),\Ani_{\pi})\hookrightarrow T,$$ whose essential image is the sub $\infty$-category of \emph{finite locally constant} objects of $T$, see~\citet[Thm.~4.3]{Hoyois2015HigherGalois}. Here, $\Pi_{\infty}(T)\in \Pro(\Ani)$ is the \emph{shape} of $T$, a homotopy theoretical invariant that follows the idea of homotopy types for topological spaces. 
The monodromy results show that the shape of an $\infty$-topos stores enough homotopy theoretical information on the $\infty$-topos to classify certain locally constant objects. However, it does not suffice to reconstruct the whole $\infty$-topos.

For coherent $1$-topoi, the theory of \emph{ultracategories} provides a reconstruction theorem for the whole $1$-topos using the \emph{ultracategory of points}; see~\zcref{subsubsec:cc}. 
More recently, the formalism of condensed/pyknotic mathematics has given a new approach. For a quasi-compact and quasi-separated scheme $X$, \citet{barwick2018exodromy} construct a \emph{profinite category} $\mb{Gal}(X)$, whose underlying category is simply the category of geometric points of $X$ with morphisms being specialisations in the \'etale topology. The continuous actions by this topological category $\mb{Gal}(X)$ indeed classify all constructible sheaves over $X$ with the \'etale topology, and this is called the \emph{exodromy theorem} in \emph{loc.\ cit.} This approach also has the advantage that it is done in a higher categorical context, where sheaves can have values in $\infty$-categories, instead of just 1-categories.

\citet{wolf2022pro} has extended this result by showing that $\mb{Gal}(X)$ also classifies pro-\'etale sheaves on $X$, which is called the \emph{pro-\'etale exodromy theorem}. For that, one views $\Gal(X)$ as an object in \emph{condensed categories}, where it  represents a condensed version of the category of points of the \'etale topos. In the condensed language, this establishes an equivalence below for suitable $\infty$-categories $\mc E$, 
\[ \sh\hyp(X^{\textrm{pro\'et}};\mc E) \simeq \Fun\cont(\mb{Gal}(X),\Cond(\mc E)). \]
On the left, we have the $\infty$-category of $\mc E$-valued hypersheaves on the pro-\'etale site of $X$, and on the right we have the $\infty$-category of continuous functors from $\mb{Gal}(X)$ viewed as a condensed category to the associated big condensed $\infty$-category of $\mc E$ (cf.~\zcref{condensedobject}).

A proof of these exodromy theorems completely in the condensed formalism and for arbitrary schemes is given by~\citet{bruyn_condensed_2026}, whose mathematical treatment greatly inspired the current paper. In fact, \emph{loc.\ cit.}\ has also upgraded the \'etale exodromy theorem from the classification of constructible sheaves to all \'etale sheaves, providing the following equivalence,
\[ \sh\post(X\et;\mc E) \simeq \Fun\cont(\mb{Gal}(X),\uv{\mc E}). \]
Here, on the left is the $\infty$-category of $\mc E$-valued Postnikov-complete \'etale sheaves over $X$, and on the right is the $\infty$-category of continuous functors from the condensed category $\mb{Gal}(X)$ to the small condensed $\infty$-category associated to $\mc E$ (cf.~\zcref{smallcondensedobject}). It is this version of the \'etale exodromy theorem and the previous pro-\'etale exodromy theorem we are going to generalise in this paper to all lextensive and coherent $\infty$-categories; see~\zcref{subsec:mainresult} for a summary.

Finally, we also note here that the various exodromy theorems encode the topological information on the category $\mb{Gal}(X)$ in a different way: though it has a concrete profinite topology, it is crucial to regard $\Gal(X)$ as a condensed category. One of the main motivations for the condensed formalism is to have a better way to equip algebraic data with topological information; for this we refer the reader to~\citet{scholze2026lectures}. We will soon see that in the case of categorical logic, finding an alternative way of encoding the topological information on points is even more necessary.

\subsubsection{Conceptual completeness of first-order logic}\label{subsubsec:cc}

Though in appearance unrelated, this line of development in algebraic geometry actually has a close parallel in categorical logic. Via the syntactic category construction and functorial semantics, first-order theories, also called coherent theories in categorical logic (cf.~\citet[D1.3]{johnstone2002sketches}), can indeed be identified as coherent categories; by taking the corresponding sheaf topoi, they can in turn be identified as coherent topoi (cf.~\citet[D1 \& D3]{johnstone2002sketches}). The \'etale topos of a quasi-compact quasi-separated scheme is in particular coherent, and it indeed can be viewed as the classifying topos of some first-order theory.

From a logical perspective, the points of the classifying coherent topos of a theory are the same thing as \emph{models} of that theory. For instance, categories of algebraic structures, including groups, rings, modules, etc., are all categories of models of some coherent theory. The \emph{completeness theorem} of first-order logic proven by~\citet{Godel1929}, which via the lens of categorical logic is equivalent to Deligne's theorem that every coherent topos has enough points, says that every first-order theory has enough models. A natural question then is whether we can \emph{reconstruct} the syntax, viz.\ the coherent category or its associated coherent sheaf topos, from the category of models.

As in algebraic geometry, this is only possible if we equip the points with additional topological data. In the context of classical propositional logic, this is possible, and the result is known as \emph{Stone duality}~\cite{stone1936theory}. But we run into an immediate problem for first-order logic: the category of models of a first-order theory is in general \emph{large}, and so it does not make too much sense to equip it with a genuine \emph{topology}. The ingenuity of~\citet{makkai1982stone} is to equip the category of points of a first-order theory with a so-called \emph{ultrastructure}, which in some sense categorifies the ultranet convergence description of a topological space. The main result of \emph{ibid.}\ is that the syntax of the theory itself, viz.\ its classifying pretopos, can be recovered by looking at functors to $\Set$ from the category of models of this theory which preserve these ultraproducts. This result is often called \emph{conceptual completeness} in categorical logic.

Recently, there has been a lot of work around ultracategories. \citet{lurie2018ultracategories} has reformulated the notion of an ultracategory \`a la Makkai and produces a new proof of conceptual completeness. He introduces the new notion of a \emph{left ultrafunctor}, and has shown that the whole coherent topos can be recovered by the category of left ultrafunctors from the ultracategory of points to $\Set$. The notion of a left ultrafunctor also exhibits the close connection between \emph{ultracategories} and \emph{condensed categories}: the 2-category of ultracategories and left ultrafunctors \emph{embeds fully faithfully} into the 2-category of topological stacks, or equivalently, condensed categories (cf.~\citet[Thm.~4.3.3]{lurie2018ultracategories}). Furthermore, there has been a generalisation of the notion of ultracategories, called \emph{virtual ultracategories}, which provides a more general reconstruction theorem for all topoi with enough points (cf.~\citet{saadiaExtendingConceptualCompleteness2025,hamadGeneralisedUltracategoriesConceptual2025,vangoolToposesEnoughPoints2026}). 

For a quite different approach, the recent paper of~\citet{di2026conceptual}, following the framework of~\citet{di2025logic}, has proven conceptual completeness for various different fragments of geometric logics, including the coherent one, by exploiting the 2-categorical structures in the 2-category of topoi. This is based on the observation in~\citet{di_liberti_geometry_2022} that the ultrastructure on the points of a coherent topos can be equivalently viewed as a \emph{Kan injectivity} property of coherent topoi in the 2-category of topoi. 

\subsection{Main result in this paper}\label{subsec:mainresult}

The main results in this paper are the pro-\'etale and \'etale exodromy theorems for lextensive $\infty$-categories (\zcref{def:lextensive}) and (bounded) positively coherent $\infty$-categories (\zcref{def:positive}). In particular, we generalise the conceptual completeness theorem in categorical logic to a higher categorical context, with a proof purely in the condensed formalism. 

For a lextensive $\infty$-category $\mc C$, the pro-\'etale exodromy classifies its pro-\'etale sheaves via its condensed $\infty$-category of points, where the pro-\'etale site on $\mc C$ is simply defined to be its pro-completion $\mc C\pro$.

\begin{thm}[\ref{exodromylextensive}]
  Let $\mc C$ be a small lextensive $\infty$-category. Let $\mc E$ be an $\infty$-category with finite products. There is an equivalence for pro-\'etale exodromy below
  \[ \Ex \colon \sh_+(\mc C\pro;\mc E) \simeq \Fun\cont(\Mod^+_{\mc C},\Cond^+(\mc E)). \]
\end{thm}

On the left of the equivalence is the $\infty$-category of $\mc E$-valued sheaves on the \emph{extensive} topology on $\mc C\pro$ (\zcref{def:topology}). On the right is the $\infty$-category of continuous functors from the condensed $\infty$-category of lextensive models on $\mc C$ to the big (pre-)condensed $\infty$-category associated to $\mc E$ (\zcref{condensedobject}). This pro-\'etale exodromy theorem also restricts to an \'etale exodromy theorem for lextensive $\infty$-categories:

\begin{thm}[\ref{etexodromylextensive}]
  Let $\mc C$ be a small lextensive $\infty$-category. For any compactly assembled $\infty$-category $\mc E$, the pro-\'etale exodromy equivalence in~\zcref{exodromylextensive} restricts to an \'etale exodromy
  \[ \Ex\et \colon \sh_+(\mc C;\mc E) \simeq \Fun\cont(\Mod^+_{\mc C},\uv{\mc E}). \]
\end{thm}

On the left of the equivalence we have the $\infty$-category of $\mc E$-valued sheaves on the extensive topology on $\mc C$, which now may be called \emph{\'etale sheaves}. On the right is the $\infty$-category of continuous functors from the condensed $\infty$-category of models of $\mc C$ to the small condensed $\infty$-category associated to $\mc E$ (\zcref{smallcondensedobject}). 

We also prove corresponding pro-\'etale and \'etale exodromy theorems for bounded positively coherent $\infty$-categories:

\begin{thm}[\ref{exodromypretopos}]
  Let $\mc C$ be a small bounded positively coherent $\infty$-category and $\mc E$ be an $\infty$-category with finite products. There is a pro-\'etale exodromy equivalence,
  \[ \Ex \colon \sh_+(\mc C\acyc\pro;\mc E) \simeq \Fun\cont(\Mod_{\mc C},\Cond^+(\mc E)). \]
\end{thm}

\begin{thm}[\ref{etexodromypretopos}]
  Let $\mc C$ be a small bounded positive category. For any $k\in\N$, we have 
  \[ \Ex\et_{\le k} \colon \sh_{\le k}(\mc C) \simeq \Fun\cont(\Mod_{\mc C},\uv{\Ani}_{\le k}). \]
  In particular, for $\mc E$ a compactly assembled presentable category, there is an equivalence for \'etale exodromy
  \[ \Ex\et \colon \sh\post(\mc C;\mc E) \simeq \Fun\cont(\Mod_{\mc C},\uv{\mc E}). \]
\end{thm}

Note that by taking $\mc E$ to be $\Ani$ in~\zcref{etexodromypretopos}, we obtain an equivalence between the $\infty$-category of Postnikov-complete coherent sheaves on $\mc C$, and the $\infty$-category of continuous functors from the condensed $\infty$-category of models of $\mc C$ to the condensed $\infty$-category of anima. This then proves the $\infty$-categorical version of conceptual completeness mentioned in~\zcref{subsubsec:cc}, purely in the condensed formalism.

From a technical perspective, the proofs of these theorems mainly rely on the observation that we can classify the pro-\'etale site of lextensive and bounded positively coherent $\infty$-categories by their \emph{models valued in profinite sets}. For a lextensive $\infty$-category $\mc C$, let $\Prof_{\mc C}^+$ be the $\infty$-category of profinite sets equipped with a \emph{lextensive} $\mc C$-model, which, as a cartesian fibration over the category of profinite sets $\Prof$, is simply the fibrewise opposite of $\Mod^+_{\mc C}$ (\zcref{lextensivemodelfib}).

\begin{thm}[\ref{lextensiveclassifypro}]
 Let $\mc C$ be a small lextensive $\infty$-category. We have an adjoint equivalence over $\Prof$:
  \[\begin{tikzcd}
    {\mc C\pro} && {\Prof^+_{\mc C}} \\
    & \Prof
    \arrow[""{name=0, anchor=center, inner sep=0}, "{\pf{(-)}}", curve={height=-12pt}, from=1-1, to=1-3]
    \arrow["{\pf\pi}"', from=1-1, to=2-2]
    \arrow[""{name=1, anchor=center, inner sep=0}, "\Gamma", curve={height=-12pt}, from=1-3, to=1-1]
    \arrow["{\pf\pi}", from=1-3, to=2-2]
    \arrow["\simeq"{description}, draw=none, from=0, to=1]
  \end{tikzcd}\]
\end{thm}

For a bounded positively coherent $\infty$-category $\mc C$, let $\Prof_{\mc C}$ similarly be defined as the $\infty$-category of profinite sets equipped with a \emph{coherent} $\mc C$-model. The fibration $\Prof_{\mc C}$ now corresponds to \emph{acyclic objects} in the pro-\'etale site of $\mc C$. Lurie calls these objects \emph{weakly projective}, and the equivalence below is an $\infty$-categorical generalisation of his \cite[Theorem~6.3.14]{lurie2018ultracategories}. 

\begin{thm}[\ref{coherentclassifyacycpro}]
  Let $\mc C$ be a small bounded positively coherent $\infty$-category. The equivalence in~\zcref{lextensiveclassifypro} restricts to one between acyclic pro-objects of $\mc C$ and profinite models of $\mc C$:
  \[\begin{tikzcd}
    {\mc C\pro\acyc} && {\Prof_{\mc C}} \\
    & \Prof
    \arrow[""{name=0, anchor=center, inner sep=0}, "{\pf{(-)}}", curve={height=-12pt}, from=1-1, to=1-3]
    \arrow["{\pf\pi}"', from=1-1, to=2-2]
    \arrow[""{name=1, anchor=center, inner sep=0}, "\Gamma", curve={height=-12pt}, from=1-3, to=1-1]
    \arrow["{\pf\pi}", from=1-3, to=2-2]
    \arrow["\simeq"{description}, draw=none, from=0, to=1]
  \end{tikzcd}\]
\end{thm}

Finally, in~\zcref{sec:future}, we will come back to comparing the relationship between the exodromy theorems we prove in this paper, and the exodromy theorems in the context of algebraic geometry as mentioned in~\zcref{subsubsec:grothendieckGalois}, and indicate some future directions.

\subsection{Convention and notation}\label{subsec:convention}

From this point on, the word \emph{category} refers to the notion \emph{$\infty$-category}. Ordinary categories will be referred to as 1-categories. By a topos we also mean an $\infty$-topos in the sense of~\citet{lurie2009higher}. $\Set$ is the 1-category of sets, $\Ani$ the category of anima, and $\Cat_\infty$ the category of categories. 

For a category $\mc C$ and any integer $k \ge -2$, we use $\mc C_{\le k}$ to denote the full subcategory of $\mc C$ on $k$-truncated objects. If $\mc C = \mc C_{\le k-1}$ for some $k \ge -1$, then we say $\mc C$ is a $k$-category. We also define the union $\mc C_{<\infty} \coloneq \bigcup_{k\ge-2}\mc C_{\le k}$, and say $\mc C$ is \emph{bounded} if $\mc C = \mc C_{<\infty}$.

Suppose $\mc C$ has fibre products. A \emph{groupoid object} $G$ in $\mc C$ is a simplicial object $G \colon \Delta\op \to \mc C$ satisfying the groupoidal Segal conditions (cf.~\citet[Def.~6.1.2.7]{lurie2009higher}). The colimit of $G$ will be called its \emph{geometric realisation}, and is denoted as $\geo G$. Any map $f \colon \f \to \p$ in $\mc C$ induces a groupoid object $\cnv(f)$, called the \emph{\v{C}ech nerve} of $f$. We also use $\cnv^+(f)$ to denote the corresponding augmented simplicial object. By dualising, the limit of a cogroupoidal object $F$, called its \emph{totalisation}, will be denoted as $\Tot F$.

For a site $(\mc C,J)$, i.e.\ a category $\mc C$ with a Grothendieck topology $J$, we write $\sh(\mc C,J)$ for the topos of sheaves on $(\mc C,J)$. Its hypercompletion and Postnikov-completion are denoted as $\sh\hyp(\mc C,J)$ and $\sh\post(\mc C,J)$, respectively. These notions of sheaves apply more generally to any category $\mc E$ with enough limits. We write $\sh(\mc C;\mc E)$, $\sh\hyp(\mc C;\mc E)$, and $\sh\post(\mc C;\mc E)$ for $\mc E$-valued sheaves, hypersheaves, and Postnikov-complete sheaves, respectively. For a $1$-site, $\sh_{\le 0}(\mc C,J) \coloneq \sh(\mc C,J;\Set)$ is the $1$-topos of sheaves of \emph{sets} on $\mc C$. 

If the topology $J$ is understood from the context, we may also omit mentioning it explicitly. In this paper, we denote by $\sh(\mc C)$ the sheaf topos for the \emph{coherent topology} on a suitable category $\mc C$. We also consider the weaker \emph{extensive topology}, where we write the sheaf topos as $\sh_+(\mc C)$. See~\zcref{subsec:recol} for more information.

In this paper we will also run into many functors $\rg S \colon \mc C \to \sh(S)$ from $\mc C$ to the sheaf topos over some profinite set. In this case, we will often denote the dependency of $\rg S$ on $\mc C$ via a superscript, i.e.\ for any $\varphi\in\mc C$, we will write $\rg S^\varphi$ for its value at $\varphi$ in $\sh(S)$.

We often denote the initial and terminal objects in a category as $0$ and $1$, respectively. We will mark the unique map out of an initial object by $?$, and the unique map into a terminal object by $!$. Further, we use $1$ to denote the map $1 \rightarrow 1$.

\subsection*{Acknowledgement}

We thank \emph{Remy van Dobben de Bruyn} and \emph{Sebastian Wolf} for their helpful comments concerning an early draft of this work.

CM gratefully acknowledges support by Deutsche For\-schungs\-ge\-mein\-schaft (DFG, German Research Foundation) through the Collaborative Research Centre TRR 326 Geometry and Arithmetic of Uniformized Structures, project number 444845124, and Germany's Excellence Strategy EXC 2044/2 - 390685587, Mathematics Münster: Dynamics-Geometry-Structure.

\section{Preliminaries}

\subsection{Recollection on categorical notions}\label{subsec:recol}

In this subsection, we recall some classes of categorical structures related to categorical logic that will be important for this paper. 

\begin{definition}[Extensive and lextensive categories]\label{def:lextensive}
  A category $\mc C$ is \emph{extensive} if it has finite disjoint and universal coproducts. Concretely, $\mc C$ has finite coproducts, the pullbacks of coproduct inclusions exist, and for any finite coproduct $\f \simeq \coprod_{i\in n}\f_i$, the canonical map below is an equivalence 
  \[ \mc C/\f \simeq \prod_{i\in n}\mc C/\f_i. \]
  If $\mc C$ has finite limits and is extensive, then we say $\mc C$ is \emph{lextensive}. A functor $F \colon \mc C \to \mc D$ between extensive (resp.\ lextensive) categories is \emph{extensive} (resp.\ \emph{lextensive}) if it preserves finite coproducts (resp.\ finite coproducts and finite limits). The full subcategory of extensive (resp.\ lextensive) functors will be denoted as 
  \[ \Fun^+(\mc C,\mc D) \subseteq \Fun(\mc C,\mc D) \quad \text{(resp.\ $\Fun\lext(\mc C,\mc D) \subseteq \Fun(\mc C,\mc D)$)}. \]
\end{definition}

\begin{remark}[Lextensive and extensive 1-categories]
  \zcref{def:lextensive} coincides with the classical definition of (l)extensive $1$-categories.
\end{remark}

\begin{remark}[Disjunctive theories]\label{rem:disjunctivetheory}
  As mentioned in~\zcref{subsubsec:cc}, via the syntactic category construction, first-order theories in general correspond to coherent 1-categories. Lextensive 1-categories correspond to a more specific type of first-order theories, called \emph{disjunctive} in~\citet{johnstone2006syntactic}; also see~\citet[\S4.3]{di2025logic}. All algebraic theories are in particular disjunctive. Other examples include the theory of strong local rings (cf.~\citet{JOHNSTONE1977238}), the theory of fields (with a particular characteristic), etc.
\end{remark}

\begin{remark}[Truncated objects in extensive categories]\label{truncatedinextensive}
  If $\mc C$ is extensive, then for any $n \ge 0$ we have that $n$-truncated objects are closed under finite coproducts. Indeed, if $\set{\f_i}_{i\in m}$ are all $n$-truncated in $\mc C$, then for any $\chi\in \mc C$, by extensivity there is a natural equivalence as follows,
  \[ \mc C(\chi,\coprod_{i\in m}\f) \simeq \ct_{\chi \simeq \coprod_{i\in m}\chi_i}\prod_{i\in m}\mc C(\chi_i,\f_i). \]
  By assumption, every $\mc C(\chi_i,\f_i)$ is an $n$-groupoid. Since any two finite disjoint decompositions of $\chi$ can be refined to a common decomposition, the colimit is filtered. Now it suffices to note that for any $n \ge 0$, $n$-truncated groupoids are closed under products and filtered colimits.
\end{remark}

\begin{definition}[Regular categories]
  A category $\mc C$ with finite limits is \emph{regular} if the geometric realisation of the \v{C}ech nerve for any map exists, and is preserved under pullbacks. A functor $F \colon \mc C \to \mc D$ between regular categories is \emph{regular} if it is left exact and preserves realisations of \v{C}ech nerves. We write the full subcategory of regular functors as
  \[ \Fun\reg(\mc C,\mc D) \subseteq \Fun(\mc C,\mc D). \]
\end{definition}

\begin{remark}[Image factorisation]
  For a map $f \colon X \to Y$ in a regular category $\mc C$, we use $\im f$ to denote the geometric realisation of its \v{C}ech nerve, which is also called its \emph{image}. It is shown by~\citet[Prop.~2.1.4(1)]{stefanich_derived_2023} that the unique factorisation $\im f \hook Y$ is always $-1$-truncated, hence a monomorphism. The map $f$ is called an \emph{effective epimorphism} if $\im f \hook Y$ is actually an equivalence. This also provides an alternative characterisation of regular categories, where a category $\mc C$ with finite limits is regular if and only if every morphism in $\mc C$ can be written as a composition of an effective epimorphism and a monomorphism, and the collection of effective epimorphisms is closed under pullbacks. From this it is easy to see that a 1-category is regular in this sense if and only if it is a regular 1-category in the usual sense.
\end{remark}

\begin{definition}[Positive categories]\label{def:positive}
  A category $\mc C$ is \emph{positively coherent}, or simply \emph{positive}, if it is both lextensive and regular. A functor $F \colon \mc C \to \mc D$ between positive categories is \emph{coherent} if it is regular and lextensive, and we denote the full subcategory of coherent functors as 
  \[ \Fun\coh(\mc C,\mc D) \subseteq \Fun(\mc C,\mc D). \]
\end{definition}

\begin{remark}[Coherent categories]\label{rem:cohandpos}
  In categorical logic, the more common notion is a \emph{coherent (1-)category}, which should not be confused with the property of a topos to be coherent. A coherent category $\mc C$ can be defined as a regular category such that for any object $X$ the subobject lattice $\sub_{\mc C}(X)$ forms a distributive lattice, and the lattice operations are preserved by pullbacks. A positive category is always coherent, because the join of a finite family of subobjects $\set{X_i \hook X}_{i\in n}$ is the image of $\coprod_{i\in n}X_i \to X$. Since both coproducts and images are preserved by pullbacks by assumption, so are these joins. 
  
  However, from the perspective of categorical logic, there is no loss of generality working with positive categories instead of coherent categories: positive categories form a full subcategory of the category of coherent categories and coherent functors; furthermore, every coherent category $\mc C$ has a \emph{positivisation} $\mb{Pos}(\mc C)$, universal among all positive categories. For more details on the construction of $\mb{Pos}(\mc C)$, see~\citet[A1.4]{johnstone2002sketches}; though the construction there is for coherent 1-categories, the same idea works for arbitrary coherent categories.
\end{remark}

\begin{remark}[Exact categories]
    There is also a corresponding notion of an \emph{exact category} (cf.~\citet[Def.~2.2.1]{stefanich_derived_2023}), where a regular category is exact if every groupoid object inside is effective, i.e.\ every groupoid object will be the \v{C}ech nerve of some morphism. However, unlike the previously introduced notions, exactness in this sense does not specialise to the classical notion on 1-categories (cf. Warning~2.2.6 of \emph{loc.\ cit.}), and we may refer to the latter as \emph{1-exact}. Classically, an 1-exact positive 1-category is called a \emph{pretopos}, and plays an important role in categorical logic. However, for this paper we will work with the weaker notion of a positive category. On a practical level, we want this work to be simultaneously applicable to both the $\infty$-categorical and 1-categorical contexts. On a theoretical level, as we will see, the pro-\'etale site of an (1-)exact category need not be (1-)exact any more (cf.~\zcref{rem:prodoesnotpreserveexact}); thus it is more convenient to work with positive categories.
\end{remark}

\begin{definition}[Recollection of Grothendieck topologies]\label{def:topology}
    We recall several classes of subcanonical Grothendieck topologies on a category $\mc C$:
    \begin{itemize}
        \item[a)] If $\mc C$ is extensive, the \emph{extensive topology} is generated by finite covering families of the form $\set{\iota_i \colon X_i \hook X}_{i\in n}$, where $\coprod_{i\in n}X_i \simeq X$ and $\iota_i$ are coproduct inclusions.
        \item[b)] If $C$ is regular, the \emph{regular topology} is generated by singleton covering families of the form $\set{q \colon Y \surj X}$, where $q$ is an effective epi.
        \item[c)] If $\mc C$ is coherent, the \emph{coherent topology} on $\mc C$ is generated by finite covering families of the form $\set{q_i \colon X_i \to X}_{i\in n}$, where $[q_i]_{i\in n} \colon \coprod_{i\in n}X_i \surj X$ is an effective epi.
    \end{itemize}
\end{definition}

\begin{remark}[Sheaves on extensive categories]\label{rem:extensivesheafhypercomplete}
    If $\mc C$ is extensive, as mentioned in~\zcref{subsec:convention}, we will use $\sh_+(\mc C)$ to denote the sheaf topos on $\mc C$ with the extensive topology. By construction, the sheaf condition is purely categorical
    \[ \sh_+(\mc C) \simeq \Fun^\times(\mc C\op,\Ani), \]
    where on the right we have the full subcategory of those functors preserving finite products. We remark that the topos $\sh_+(\mc C)$ is already \emph{hypercomplete}. By definition, every covering on $\mc C$ is of the form $\set{X_i \hook X}_{i\in n}$ where $X \simeq \coprod_{i\in n}X_i$. Hence, $X_i \times_X X_j \simeq 0$ where $i \neq j$. This shows that there are no non-trivial hypercoverings on $\mc C$ for the extensive topology, thus every ordinary sheaf is automatically hypercomplete. 
\end{remark}

\begin{remark}[Sheaves on positive categories]
    A positive category is simultaneously lextensive, regular, and coherent, thus it can be equipped with the extensive, regular, and coherent topologies. Without further specification, for a positive category $\mc C$, by $\sh(\mc C)$ we always mean the sheaf topos with the coherent topology. If we want to consider the sheaf topoi for the weaker regular or extensive topologies, we will explicit write $\sh_r(\mc C)$ or $\sh_+(\mc C)$ for them, respectively. 
\end{remark}

\begin{example}[Sheaves on the category of profinite sets]\label{densesiteextr}
  Let $\Prof$ be the 1-category of profinite sets. It is a positive 1-category, and so has a coherent topology on it. Let $\Extr$ be the full subcategory of $\Prof$ on
  extremally disconnected spaces. Typical examples include the \emph{Stone-\v{C}ech compactification} $\beta I$ for a discrete set $I$; equivalently, $\beta I$ is the space of \emph{ultrafilters}
  on $I$. Every profinite set $S$ admits a canonical surjection $\beta S \surj S$ where one takes the underlying (discrete) set of $S$ in $\beta S$.
  Thus, by~\citet[Cor.~A.7]{Aoki_2023} we have an equivalence 
  \[ \sh\hyp(\Prof) \simeq \sh\hyp(\Extr). \]
On the left we have the coherent topology on $\Prof$, and on the right it is restricted to $\Extr$. Explicitly, this becomes the \emph{extensive topology} on $\Extr$, because every surjection between spaces in $\Extr$ has a section, as $\Extr$ are exactly the projective objects in the category of compact Hausdorff spaces (cf.~\citet{gleason1958projective}). Thus, by~\zcref{rem:extensivesheafhypercomplete}, the above hypercomplete sheaf topos is equivalently given as follows
  \[ \sh\hyp(\Prof) \simeq \sh_+(\Extr) \simeq \Fun^\times(\Extr\op,\Ani). \]
\end{example}

\subsection{Stone duality and sheaves on profinite sets}

Let $\BA$ be the 1-category of Boolean algebras, and $\Prof$ the 1-category of profinite sets. Stone duality states that there exists a contravariant equivalence between the two 1-categories,
\[\begin{tikzcd}
	{\BA\op} & \Prof.
	\arrow[""{name=0, anchor=center, inner sep=0}, "\spec", curve={height=-12pt}, from=1-1, to=1-2]
	\arrow[""{name=1, anchor=center, inner sep=0}, "{B_-}", curve={height=-12pt}, from=1-2, to=1-1]
	\arrow["\simeq"{description}, draw=none, from=0, to=1]
\end{tikzcd}\]
Given a Boolean algebra $B$, the underlying set of $\spec B$ is given by $\BA(B,2)$. Given $S\in\Prof$, $B_S$ is simply the Boolean algebra $\mathrm{Clop}(S)$ of clopen subsets of $S$. 

Under this equivalence, we can look at the sheaf topos on a Boolean algebra, or, equivalently, its corresponding Stone spectrum. For $S$ a profinite set, the topology on $S$ restricts to the coherent topology of the Boolean algebra $B_S$ of its clopen subsets, which form a basis of $S$. Any profinite set is zero-dimensional, so $\sh(S)$ has locally homotopy dimension $\leq 0$ and is already Postnikov-complete by~\citet[Prop.~7.2.1.10, Thm.~7.2.3.6]{lurie2009higher}. Hence, by~\citet[Cor.~A.8]{Aoki_2023}, we have an equivalence
\[ \sh(S) \simeq \sh(B_S). \]
In fact, this topos has the following simpler description:

\begin{lemma}\label{rem:Booleansheavesdisjoint}
    For any Boolean algebra $B$, there is an equivalence 
    \[ \sh(B) \simeq \Fun^{d,\times}(B\op,\Ani), \]
    where $\Fun^{d,\times}$ denotes the full subcategory of functors sending disjoint finite joins in $B$ to finite products.
\end{lemma}
\begin{proof}
    For a Boolean algebra $B$, note that any finite join can indeed be refined to a \emph{disjoint} union; equivalently, on the side of Stone spaces, any finite join of clopen subsets can be refined to a \emph{disjoint} union of smaller clopen subsets. Hence, the coherent topology on $B$ can be detected simply by disjoint coproducts.
\end{proof}

Finally, we mention that just like the sheaf representation of a commutative ring on its affine spectrum, Stone duality induces a sheaf representation of Boolean algebras as well. Unlike the structure sheaf for affine schemes, which is an additional data, the structure sheaves for Boolean algebras are uniformly given by the internal Boolean algebra $2 \simeq 1 + 1$.

\begin{proposition}[Sheaf representation of Boolean algebras]\label{genericBAonsheaf}
  Let $S$ be a profinite set. For the sheaf $2\cong 1 + 1\in\sh(S)$ and $b\in B_S$, we have a natural equivalence
  \[ 2(b) \simeq B_S/b. \]
\end{proposition}
\begin{proof}
  Note that for $b\in B_S$ corresponding to a clopen subset $U_b$ of $S$, by Stone duality its value at the constant sheaf $2$ is given by
  \[ 2(b) \cong \mb{Cont}(U_b,2) \cong B_{U_b} \cong B_S/b. \qedhere \]
\end{proof}

\subsection{Condensed and pre-condensed objects}\label{subsec:condensed}

Now, we introduce the formalism of condensed mathematics we are going to work with. Of particular interest is the notion of a \emph{(pre-)condensed category}, which is a functor 
\[ \mc A \colon \Prof\op \to \Cat_\infty \]
that is a hypersheaf for the coherent (extensive) topology on $\Prof$. In this subsection, we give various constructions generating (pre-)condensed categories.

\subsubsection{The big (pre-)condensed category}

\begin{definition}\label{condensedobject}
  For $\mc E$ a category with finite products, the \emph{big pre-condensed category of $\mc E$} is a functor $\Cond^+(\mc E) \colon \Prof\op \to \Cat_\infty$,
  \[ \Cond^+(\mc E)(S) \coloneq \sh_+(\Prof/S;\mc E), \]
  where, as before, $\sh_+$ denotes taking sheaves for the \emph{extensive} topology on $\Prof/S$. For $\mc E$ with small limits, the \emph{big condensed category of $\mc E$} is given by
  \[ \Cond(\mc E)(S) \coloneq \sh\hyp(\Prof/S;\mc E). \]
  By construction, there is a fully faithful embedding $\Cond(\mc E) \hook \Cond^+(\mc E)$. 
\end{definition}

\begin{remark}[The underlying category of (pre-)condensed objects]
  By construction, the \emph{category of condensed objects in $\mc E$} is the global section $\Cond(\mc E)(*)$; we may similarly define the \emph{category of pre-condensed objects in $\mc E$}. 
\end{remark}

\begin{remark}[Condensed objects for presentable categories]\label{condensedforpresentable}
  If $\mc E$ is a presentable category, then we have the following natural equivalences,
  \[ \sh\hyp(\Prof/S;\mc E) \simeq \sh\hyp(\Prof/S) \otimes \mc E \simeq \sh_+(\Extr/S)\otimes\mc E \simeq \sh_+(\Extr/S;\mc E), \]
  where $\otimes$ is the Lurie tensor product, and the middle equivalence is obtained similarly as in~\zcref{densesiteextr}.
\end{remark}

We observe that~\zcref{condensedobject} indeed deserves the name:

\begin{proposition}
  For a category $\mc E$ with finite products, the pre-condensed category
  \[ \Cond^+(\mc E) \colon \Prof\op \to \Cat_\infty \] 
  is a (hyper)sheaf for the extensive topology on $\Prof$. Similarly, for $\mc E$ with small limits, the condensed category 
  \[ \Cond(\mc E) \colon \Prof\op \to \Cat_\infty \]
  is a hypersheaf for the coherent topology on $\Prof$.
\end{proposition}
\begin{proof}
  For the second claim, see~\citet[Cor.~A.1.16]{bruyn_condensed_2026}. For the first claim, we show that the functor $\sh_+(\Prof/-,\mc E)$ carries finite coproducts to finite products. Since $\Prof$ is extensive, for any finite coproduct $S \coloneq \coprod_{i\in n}S_i$ in $\Prof$, 
  \[ \Prof/S \simeq \prod_{i\in n}\Prof/S_i. \]
  This way, we have
  \begin{align*}
    \Cond^+(\mc E)(S)
    &\simeq \Fun^\times((\Prof/S)\op,\mc E) \\
    &\simeq \Fun^\times(\prod_{i\in n}(\Prof/S_i)\op,\mc E) \\
    &\simeq \prod_{i\in n}\Fun^\times((\Prof/S_i)\op,\mc E) \simeq \prod_{i\in n}\Cond^+(\mc E)(S_i).
  \end{align*}
  The third equivalence exploits the fact that the category of categories with finite products and finite product preserving functors has finite \emph{biproducts}. For a 1-categorical proof, see~\citet[Prop.~5.1]{nunes2026free}; the same proof works for higher categories.
\end{proof}

\subsubsection{The small condensed category}

There is an alternative construction of a condensed category from $\mc E$:

\begin{definition}\label{smallcondensedobject}
  For a compactly assembled presentable category $\mc E$ in the sense of~\citet[\S21.1.2]{lurie2018spectral},
  the \emph{small condensed category of $\mc E$} is a functor $\uv{\mc E} \colon \Prof\op \to \Cat_\infty$,
  \[ \uv{\mc E}(S) \coloneq \sh\post(S;\mc E). \]
  This is a condensed category by~\citet[Cor.~2.8(2)]{haine_descent_2022}.
\end{definition}

\begin{remark}[The small condensed category inside the big condensed category]\label{smallcondintobigcond}
    For any compactly assembled presentable category $\mc E$, $\uv{\mc E}$ is a condensed full sub-category of $\Cond(\mc E)$, and hence $\Cond^+(\mc E)$. Explicitly, for any profinite set $S$, there is a fully faithful inclusion of sites $\iota \colon B_S=\mathrm{Clop}(S) \hook \Prof/S$, sending an object in $B_S$, viz.\ a clopen subset of $S$, to the inclusion in $S$. 
    By taking the left Kan extension along $\iota\op$, we get a fully faithful inclusion
    \[ \lan_{\iota\op} \colon \sh\post(S;\mc E) \to \sh\post(\Prof/S;\mc E) \subseteq \sh\hyp(\Prof/S;\mc E), \]
    see \citet[Cor. 4.9]{haine_descent_2022}.
    For any sheaf $F\in\sh\post(S;\mc E)$ and any $f \colon T \to S$ in $\Prof/S$,
    \[ \lan_{\iota\op} F(T) \simeq \ct_{T \to U}FU, \] where the colimit runs over all maps $T\rightarrow U$ with $U\in B_S$. In fact, \citet[Lem.~4.6]{scholze2026berkovich} has shown that the fully faithful subcategory $\sh\post(S;\mc E) \subseteq \sh\hyp(\Prof/S;\mc E)$ consists of exactly those hypersheaves that \emph{preserve filtered colimits}.
\end{remark}

\subsubsection{Condensed category of points}

For any topos $\mc X$, we also introduce the following condensed category of points:

\begin{definition}[Condensed category of points]\label{condensedpoint}
  The \emph{condensed category of points} of a topos $\mc X$ is the functor $\Mod_{\mc X} \colon \Prof\op \to \Cat_\infty$ given by 
  \[ \Mod_{\mc X}(S) \coloneq \Fun^*(\mc X,\sh(S)) \] where the right hand side are inverse images of \emph{geometric morphisms} of topoi, i.e.\ left exact left adjoint functors.
  This is a condensed category by~\citet[Cor.~2.8(2)]{haine_descent_2022}.
\end{definition}

\begin{remark}
  If $\mc X$ is 1-localic, then for any $S\in\Prof$, $\Mod_{\mc X}(S) \simeq \Fun^*(\mc X,\sh(S))$ is a 1-category. In particular, if $\mc X$ is the classifying topos on some coherent 1-category $\mc C$, then $\Mod_{\mc X}(S)$ is equivalent to models of $\mc C$ with values in $\sh_{\le 0}(S)$.
\end{remark}

\subsection{Continuous functors}\label{subsec:continuousfunctor}

Given two (pre-)condensed categories, we also define the category of continuous functors between them as follows:

\begin{definition}[Continuous functors]\label{continuousfunctor}
  For (pre-)condensed categories $\mc A,\mc B$, the category of \emph{continuous functors} between $\mc A$ and $\mc B$ is defined by the following end, which formally is defined via a limit over the twisted arrow category (cf.~\citet[Def.~2.6]{gepner2017lax}),
  \[ \Fun\cont(\mc A,\mc B) \coloneq \int_{S\in\Prof^{\mathrm{op}}}\Fun(\mc A(S),\mc B(S)). \]
\end{definition}

The terminology of continuous functors is also justified by the following technical proposition, which will be important for our later proof of \'etale exodromy, and may also be of independent interest. Notice that for any topos $\mc X$, the category of points $\Fun^*(\mc X,\Ani)$ always has filtered colimits and they are computed pointwise, because filtered colimits in $\Ani$ commute with finite limits. The same holds when $\Ani$ is replaced by $\sh(S)$ for any profinite set $S$. This implies that each fibre of the condensed category $\Mod_{\mc X}$ has pointwise filtered colimits. They are preserved by continuous functors; for a proof see~\zcref{app:continuousfunctor}:

\begin{proposition}\label{techlemma}
  Let $\mc X$ be a topos. Any continuous functor $\mc G \colon \Mod_{\mc X} \to \uv{\Ani}$ preserves filtered colimits in each fibre.
\end{proposition}

\section{The pro-\'etale site}\label{sec:thesite}

Let $\mc C$ be an essentially small category. We will write $\mc C\pro$ for its \emph{pro-completion}. When $\mc C$ belongs to the various classes of categories from categorical logic as mentioned in~\zcref{subsec:recol}, we will also refer to $\mc C\pro$ as its \emph{pro-\'etale site}, following terminology in algebraic geometry. The goal of this section is to recall the basic construction of the pro-completion, and to show that if $\mc C$ is lextensive, regular, or positive, so is its pro-\'etale site $\mc C\pro$.
\begin{recollection}
 By construction, $\mc C\pro$ is the formal completion of $\mc C$ under cofiltered limits, which can be expressed via ind-completion as well,
\[ \mc C\pro \simeq \Ind(\mc C\op)\op. \]
By~\citet[\href{https://kerodon.net/tag/0668}{Tag 0668}]{kerodon}, $\mc C\pro$ can thus be identified as a functor category,
\[ \mc C\pro \simeq \Fun^\flat(\mc C,\Ani)\op, \]
where $\Fun^\flat(\mc C,\Ani) \subseteq \Fun(\mc C,\Ani)$ is the full subcategory of \emph{flat} functors, viz.\ those functors whose category of elements is filtered.
In particular, we have a Yoneda embedding 
\[ \mc C \hook \Fun^\flat(\mc C,\Ani)\op \simeq \mc C\pro, \] 
and this preserves all the colimits that exists in $\mc C$. We will often abuse notation and view $\mc C$ as a full subcategory of $\mc C\pro$.   
\end{recollection}
\begin{remark}[Pro-completion as formal cofiltered limits]\label{rem:formallimit}
  From~\citet[Rmk.~A.8.1.5]{lurie2018spectral}, objects in $\mc C\pro$ can also be viewed as formal cofiltered limits $\Phi = \lt_{i\in I}\f_i$ in $\mc C$, such that 
  \[ \mc C\pro(\Phi,\Psi) \simeq \mc C\pro(\lt_{i\in I}\f_i,\lt_{j\in J}\p_j) \simeq \lt_{j\in J}\ct_{i\in I}\mc C(\f_i,\p_j). \]
  Under the equivalence $\mc C\pro \simeq \Fun^\flat(\mc C,\Ani)\op$, for $\Phi = \lt_{i\in I}\f_i$ and $\p\in\mc C$, we have 
  \[ \Phi(\p) \simeq \mc C\pro(\lt_{i\in I}\f_i,\p) \simeq \ct_{i\in I}\mc C(\f_i,\p). \]
  In particular, objects in $\mc C$ are \emph{cocompact} in $\mc C\pro$. By~\citet[\href{https://kerodon.net/tag/065V}{Tag 065V}]{kerodon}, cocompact objects in $\mc C\pro$ can be identified as the \emph{idempotent completion} of $\mc C$.
\end{remark}

\begin{remark}[Pro-completion as lex functors]\label{rem:proasfunc}
  If $\mc C$ is left exact, then flat functors coincide with lex functors, and thus we have the following equivalence by~\citet[\href{https://kerodon.net/tag/0672}{Tag 0672}]{kerodon}:
  \[ \mc C\pro \simeq \Fun\lex(\mc C,\Ani)\op. \]
  In this case, for any $\Phi\in\mc C\pro$ and a finite limit $\f \simeq \lt_{i\in I}\f_i$ in $\mc C$,
  \[ \mc C\pro(\Phi,\f) \simeq \Phi(\lt_{i\in I}\f_i) \simeq \lt_{i\in I}\Phi(\f_i) \simeq \lt_{i\in I}\mc C\pro(\Phi,\f_i). \]
  This shows that the Yoneda embedding $\mc C \hook \mc C\pro$ also preserves finite limits. Furthermore, by~\citet[\href{https://kerodon.net/tag/06NM}{Tag 06NM}]{kerodon}, $\mc C\pro\op \simeq \Ind(\mc C\op)$ is \emph{$\omega$-presentable}, thus $\mc C \pro$ is in particular complete and cocomplete.
\end{remark}

\begin{remark}[Detecting colimits in the pro-completion]\label{detectingfinitecolimit}
  To show $\Phi\in\mc C\pro$ is a colimit of a diagram $\set{\Phi_i}_{i\in I}$, it suffices to show that for any $\p\in\mc C$ there is a natural equivalence 
  \[ \mc C\pro(\Phi,\p) \simeq \lt_{i\in I}\mc C\pro(\Phi_i,\p). \]
  This is due to the fact that for a general pro-object $\Psi \simeq \lt_{j\in J}\p_j$ in $\mc C\pro$, we then have natural equivalences 
  \[ \mc C\pro(\Phi,\Psi) \simeq \lt_{j\in J}\mc C(\Phi,\p_j) \simeq \lt_{j\in J}\lt_{i\in I}\mc C\pro(\Phi_i,\p) \simeq \lt_{i\in I}\mc C\pro(\Phi_i,\Psi). \]
  The final equivalence has used the fact that limits commute with limits.
\end{remark}

\begin{remark}[Pro-completion preserves local truncation]\label{rem:propreservetrunc}
  By~\citet[Rem.~5.3.5.6]{lurie2009higher}, if $\mc C$ is an $n$-category, then so is $\mc C\pro$. For instance, let $\Fin$ be the $1$-category of \emph{finite sets}. Its pro-completion $\Fin\pro \simeq \Prof$ is exactly the 1-category of profinite sets.
\end{remark}

\begin{remark}[Pro-extension and pro-adjoint functor]\label{rem:functor_procomp}
   Let $\mc C \rightarrow \mc D$ be a left exact functor of left exact categories. There is a canonical extension of $F$ to their pro-completions, $F\pro\colon \mc C\pro \rightarrow \mc D\pro$, sending a cofiltered diagram $\{C_i\}_{i \in I}$ to $\{F(C_i)\}_{i \in I}$. It preserves all limits and admits a left adjoint, the \emph{pro-adjoint} functor $G \pro\colon \mc D \pro \rightarrow \mc C\pro$. The functor $G\pro$ is given by precomposition $d\mapsto d\circ F$ and hence carries an object $d\in \mc D\pro$ to the assignment $$c\mapsto \mc D \pro(d,F(c)).$$ Then also $G\pro $ preserves cofiltered limits. Indeed, this follows as $$\mc D \pro(\lt_{i\in I} d_i,F(c))=\ct_{i \in I\op}\mc D\pro(d_i,F(c)),$$ filtered colimits in $\mc D \pro \op=\Fun\lex(\mc D, \Ani)$ are computed pointwise and precomposition preserves them.
\end{remark}

\begin{remark}[Finite diagrams in the pro-completion]\label{coherentindex}
  Let $I$ be a finite poset. By~\citet[Prop.~5.3.5.15]{lurie2009higher}, the canonical inclusion $\Fun(I,\mc C) \hook \Fun(I,\mc C\pro)$ induces an equivalence 
  \[ \Fun(I,\mc C)\pro \simeq \Fun(I,\mc C\pro). \]
  For instance, this means that a morphism $f \colon \Phi \to \Psi$ of pro-objects in $\mc C\pro$ can be written as a cofiltered limit of morphisms in $\mc C$. In this case, the following diagram commutes,
  \[
  \begin{tikzcd}
    \Fun(I,\mc C)\pro \ar[r, "\simeq"] \ar[dr, "\lim\pro"'] & \Fun(I,\mc C\pro) \ar[d, "\lim"] \\
    & \mc C\pro
  \end{tikzcd}
  \]
  essentially by the fact that limits commutes with limits.
\end{remark}

\begin{remark}[Pro-completion commutes with slices]\label{proslice}
  For any object $\f\in\mc C$, the canonical inclusion $\mc C/\f \hook \mc C\pro/\f$ induces an equivalence 
  \[ (\mc C/\f)\pro \simeq \mc C\pro/\f. \]
  This is a direct consequence of~\citet[Prop.~5.3.5.11]{lurie2009higher}. 
\end{remark}

\subsection{The pro-\'etale site for regular categories}

The following is in~\citet{stefanich_derived_2023}: 

\begin{proposition}\label{proregular}
  Let $\mc C$ be a bounded regular category. Then $\mc C\pro$ is also regular. Furthermore, a map $f \colon \Phi \to \Psi$ in $\mc C\pro$ is a mono (resp.\ effective epi) if and only if it can be written as a cofiltered limits of monos (resp.\ effective epis) in $\mc C$.
\end{proposition}
\begin{proof}
  See~\citet[Prop. 5.2.2]{stefanich_derived_2023}. The appearance of \emph{boundedness} in the assumption is due to the fact that, in general, filtered colimits in $\Ani$ do not commute with totalisations of cogroupoid diagrams. Thus, in this case, one cannot show that a cofiltered limit of effective epis in $\mc C$ will induce an effective epi in $\mc C\pro$. Of course, when $\mc C$ is bounded, then any \v{C}ech nerve is $n$-coskeletal for some $n$; thus the corresponding totalisation becomes a finite limit, and commutes with filtered colimits.
\end{proof}

\begin{remark}[Pro-completion does not preserve exactness]\label{rem:prodoesnotpreserveexact}
    Even for 1-categories, pro-completion does not preserve 1-exactness. For instance, the category $\Fin$ of finite sets is an elementary topos, thus is 1-exact. However, its pro-completion $\Fin\pro \simeq \Prof$, which is the 1-category of Stone spaces, is \emph{not} 1-exact. The 1-exact completion of $\Prof$ is the category $\Comp$ of compact Hausdorff spaces (cf.~\citet{marra_characterisation_nodate}). Similarly, pro-completions of exact categories need not be exact.
\end{remark}

\subsection{The pro-\'etale site for lextensive categories}

The structure of finite coproducts is inherited by pro-completions as well:

\begin{proposition}\label{proextensive}
  If $\mc C$ has finite coproducts (resp.\ is extensive), then so has (resp.\ is) $\mc C\pro$. 
\end{proposition}
\begin{proof}
  Given a finite family of objects $\set{\Phi_i}_{i\in n}$ in $\mc C\pro$, by~\zcref{coherentindex} we may assume that there is a cofiltered diagram $J$ such that for any $i\in n$,
  \[ \Phi_i \simeq \lt_{j\in J}\f_{ij}. \]
  We first claim that $\lt_{j\in J}\coprod_{i\in n}\f_{ij}$ is the coproduct of $\set{\Phi_i}_{i\in n}$ in $\mc C\pro$. By~\zcref{detectingfinitecolimit}, we show that for any $\p\in\mc C$, there are the following natural equivalences,
  \begin{align*}
    \mc C\pro(\lt_{j\in J}\coprod_{i\in n}\f_{ij},\p)
    & \simeq \ct_{j\in J}\prod_{i\in n}\mc C\pro(\f_{ij},\p) \\
    & \simeq \prod_{i\in n}\ct_{j\in J}\mc C\pro(\f_{ij},\p) \\
    & \simeq \prod_{i\in n}\mc C\pro(\Phi_i,\p).
  \end{align*}
  The first and third equivalences hold since $\p$ is cocompact; the second holds by the fact that filtered colimits commutes with finite limits. This shows that $\Phi \coloneq \lt_{j\in J}\coprod_{i\in n}\f_{ij}$ is indeed the coproduct $\coprod_{i\in n}\Phi_i$.
  
  Now suppose $\mc C$ is extensive. We observe the following natural equivalences,
  \begin{align*}
    \mc C\pro/\Phi
    & \simeq \mc C\pro/\lt_{j\in J}\coprod_{i\in n}\f_{ij} \\
    & \simeq \lt_{j\in J}\mc C\pro/\coprod_{i\in n}\f_{ij} \\
    & \simeq \lt_{j\in J}(\mc C/\coprod_{i\in n}\f_{ij})\pro \\
    & \simeq \lt_{j\in J}(\prod_{i\in n}\mc C/\f_{ij})\pro  \\
    & \simeq \lt_{j\in J}\prod_{i\in n}(\mc C/\f_{ij})\pro  \\
    & \simeq \prod_{i\in n}\lt_{j\in J}\mc C\pro/\f_{ij} \\
    & \simeq \prod_{i\in n}\mc C\pro/\Phi_i.
  \end{align*}
  The first equivalence holds by construction; the second holds for general limits; the third holds by~\zcref{proslice}; the forth holds by the assumption that $\mc C$ is extensive; the fifth holds by~\zcref{coherentindex}; the sixth holds since filtered colimits commute with finite limits in $\Cat_\infty$; This shows that $\mc C\pro$ is also extensive.
\end{proof}

\begin{corollary}\label{cor:boundedpositiveproetalepositive}
    If $\mc C$ is a bounded positive category, then $\mc C\pro$ is also positive.
\end{corollary}

\section{The profinite connected components of lex models}\label{sec:profinitecomponent}

Now let $\mc C$ be a small lextensive category. The main goal of this section is to construct the \emph{profinite connected components} of lex functors on $\mc C$, and show that they can always be decomposed as a \emph{lextensive} functor into the sheaf topos of its profinite connected components, followed by the global section functor. This is the crucial observation behind the characterisation of the pro-\'etale site as the category of profinite models of $\mc C$, which will later be shown in~\zcref{sec:charaterisesite}.

\begin{remark}
Note that $\Fin$ is the \emph{initial} lextensive category, where the essentially unique lextensive functor $\Delta \colon \Fin \to \mc C$ sends $n\in\Fin$ to $\Delta n = \coprod_{n}1$ in $\mc C$. Applying the functoriality of the pro-completion $(-)\pro$, we get a functor 
\[ \Delta\pro \colon \Prof \to \mc C\pro, \]
where for any profinite set $S = \lt_{i\in I}n_i$, its value is given by the cofiltered limit 
\[ \Delta\pro S \simeq \lt_{i\in I}\Delta n_i. \]   
\end{remark}
Referring to \zcref{rem:functor_procomp}, we obtain the following result:
\begin{lemma}\label{lem:connectedcomponent}
  For any lextensive category $\mc C$, $\Delta\pro$ has a left adjoint $\pf\pi$,
  \[\begin{tikzcd}
    {\mc C\pro} & \Prof,
    \arrow[""{name=0, anchor=center, inner sep=0}, "{\pf\pi}", curve={height=-12pt}, from=1-1, to=1-2]
    \arrow[""{name=1, anchor=center, inner sep=0}, "{\Delta\pro}", curve={height=-12pt}, from=1-2, to=1-1]
    \arrow["\dashv"{anchor=center, rotate=-90}, draw=none, from=0, to=1]
  \end{tikzcd}\]
 which also preserves cofiltered limits.
\end{lemma}

\begin{remark}[Connected components as spectra]\label{shapeasspectrum}
  For $\Phi\in\mc C\pro$, we call $\pf\pi\Phi$ the \emph{profinite connected components} of $\Phi$.
  By Stone duality $\Prof\simeq\BA\op$, $\pf\pi$ can be equivalently described by the following composite,
  \[
  \begin{tikzcd}
    \mc C\pro \ar[rr, bend right = 20, "\pf\pi"'] \ar[r, "{\mc C\pro(-,2)}"] & \BA\op \ar[r, "\spec"] & \Prof.
  \end{tikzcd}
  \]
  Note that $\mc C\pro(-,2)$ indeed lands in $\BA\op$ since $2$ is an internal Boolean algebra in $\mc C\pro$, and by~\zcref{truncatedinextensive} it is 0-truncated. Thus, the profinite connected component $\pf\pi\Phi$ is the spectrum of the Boolean algebra $\mc C\pro(\Phi,2)$. Also let $B_\Phi$ denote the Boolean algebra of \emph{complemented subobjects} of $\Phi$. There is a canonical equivalence $B_\Phi \simeq \mc C\pro(\Phi,2)$, since $2$ classifies complemented subobjects in a lextensive category.
\end{remark}

From now on, we often omit mentioning $\Delta$ explicitly, at least for finite sets $n\in\Fin$. In particular, we use $n$ to denote the finite coproduct $\coprod_{n}1$ in $\mc C$. In essence, the profinite connected component of a pro-object $\Phi$ measures \emph{how far away it is from preserving finite coproducts}. To see this claim, we first observe the following claim:

\begin{lemma}\label{lextensiveiff2}
  Let $F \colon \mc C \to \mc D$ be a left exact functor between lextensive categories. It preserves finite coproducts iff it preserves the coproduct $2 = 1 + 1$.
\end{lemma}
\begin{proof}
  See~\citet[C3.4.12]{johnstone2002sketches} for a proof for the 1-categorical case. The proof for the higher categorical case works completely similar, and we include it here for a self-contained treatment. Necessity is clear. For sufficiency, we first show it preserves $0$. Recall that we have a pullback in $\mc C$,
  \[
  \begin{tikzcd}
    0 \ar[r] \ar[d] \ar[dr, pullback] & 1 \ar[d] \\
    1 \ar[r] & 1 + 1.
  \end{tikzcd}
  \]
  Now if $F$ preserves $1 + 1$ and pullbacks, this implies this square is mapped to the same pullback square in $\mc D$, which gives $F 0 \simeq 0$ as $\mc D$ has disjoint coproducts. Similarly, for a binary coproduct $\f + \p$, we have pullback squares in $\mc C$, 
  \[
  \begin{tikzcd}
    \f \ar[d] \ar[dr, pullback] \ar[r] & \f + \p \ar[r] \ar[d] & \p \ar[d] \ar[dl, "\lrcorner"{anchor=center, pos=0.125, rotate=270}, draw=none] \\
    1 \ar[r] & 1 + 1 & 1. \ar[l]
  \end{tikzcd}
  \]
  These are mapped to pullbacks in $\mc D$. Since $\mc D$ is lextensive, this implies 
  \[ F(\f+\p) \simeq F\f + F\p, \]
  thus $F$ preserves finite coproducts.
\end{proof}

\begin{corollary}\label{preservecoprodiffconnected}
  An object $\Phi\in\mc C\pro$ viewed as a lex functor preserves finite coproducts if and only if $\pf\pi\Phi \simeq 1$. In particular, the category of lextensive and finite coproduct preserving functors from $\mc C$ to $\Ani$ is equivalent to the fibre of $\pf\pi \colon \mc C\pro \to \Prof$ over the point $*$,
  \[ \Fun\lext(\mc C,\Ani)\op \simeq \mc C\pro \times_{\pf\pi} \set{*}. \]
\end{corollary}
\begin{proof}
  By~\zcref{shapeasspectrum}, $\pf\pi\Phi$ is exactly the Stone spectrum of $\Phi(2)$. By~\zcref{lextensiveiff2}, $\Phi$ preserves finite coproducts if and only if $\Phi(2)$ is the 2-element Boolean algebra, if and only if $\pf\pi\Phi \cong \spec\Phi(2) \cong \set{*}$. 
\end{proof}

We can then complete our promise for this section, showing that a general pro-object $\Phi\in\mc C\pro$, viewed as a lex functor, can be factored as a \emph{lextensive} functor to the \emph{sheaf category} on its profinite connected component, followed by the global section:

\begin{proposition}\label{extendinglextensive}
  For any $\Phi \in \mc C\pro$ viewed as a lex functor on $\mc C$, it lifts to a lextensive functor $\pf\Phi \colon \mc C \to \sh(\pf\pi\Phi)$ as follows,
  \[
  \begin{tikzcd}
    \mc C \ar[r, dashed, "\pf\Phi"] \ar[dr, "\Phi"'] & \sh(\pf\pi\Phi) \ar[d, "\Gamma"] \\ 
    & \Ani.
  \end{tikzcd}
  \]
  Furthermore, for any lextensive functor $\rg S \colon \mc C \to \sh(S)$ with $S\in\Prof$, it is naturally isomorphic to its own lift after composed with the global section functor,
  \[
  \begin{tikzcd}
    \mc C \ar[r, "\rg S \simeq \pf{\Gamma\rg S}"] \ar[dr] & \sh(S) \ar[d, "\Gamma"] \\ 
    & \Ani.
  \end{tikzcd}
  \]
\end{proposition}
\begin{proof}
  Recall from~\zcref{shapeasspectrum} that $\pf\pi\Phi$ is the spectrum of the Boolean algebra $B_\Phi$, thus it suffices to specify the value of $\pf\Phi$ on each complemented subobject $U$ of $\Phi$. We construct $\pf\Phi$ as the transpose of the restricted Hom-functor,
  \[ \mc C\pro(-,=) \colon B_\Phi\op \times \mc C \to \Ani. \]
  In other words, for $\f\in\mc C$ and $U\in B_\Phi$ we have
  \[ \pf\Phi^\varphi(U) \simeq \mc C\pro(U,\f) \simeq U(\f). \]
  As a functor $\pf\Phi \colon \mc C \to \psh(B_\Phi)$, by construction, it is already left exact. It indeed lands in sheaves as these are simply functors taking disjoint coproducts to finite products by \zcref{rem:Booleansheavesdisjoint}, and since if we have $U = \coprod_{i\in n}U_i$ in $B_\Phi$, then we have 
  \[ \pf\Phi^\f(U) \simeq \mc C\pro(\coprod_{i\in I}U_i,\f) \simeq \prod_{i\in n}\pf\Phi^\f(U_i). \]
  Furthermore, by construction indeed we have natural equivalences
  \[ \Gamma\pf\Phi^\f \simeq \mc C\pro(\Phi,\f) \simeq \Phi(\f), \]
  showing that the diagram above commutes. Hence, it remains to show that $\pf\Phi$ is lextensive. It suffices to show that $\pf\Phi$ preserves $2$ by~\zcref{lextensiveiff2}. For this, we have natural equivalences
  \[ \pf\Phi^2(U) \simeq \mc C\pro(U,2) \simeq B_U \simeq B_\Phi/U. \]
  It then follows from~\zcref{genericBAonsheaf} that $\pf\Phi^2 \simeq 2$, hence $\pf\Phi$ is lextensive.

  For the other claim, first notice that indeed $\pf\pi(\Gamma\rg S) \simeq S$, because by construction 
  \[ \pf\pi(\Gamma\rg S) \simeq \spec(\Gamma\rg S^2) \simeq \spec(\Gamma 2) \simeq \spec B_S \simeq S. \]
  The first equivalence is by~\zcref{shapeasspectrum}; the second by the fact that $\rg S$ is lextensive, thus preserves $2$; the third by~\zcref{genericBAonsheaf}; and the last by Stone duality. Then by construction, it suffices to show that for any $U\in B_S$, we have a pullback in $\mc C\pro$ as below,
  \[
  \begin{tikzcd}
    \Gamma_U\rg S \ar[dr, pullback] \ar[r] \ar[d] & 1 \ar[d, "\top"] \\
    \Gamma_S\rg S \ar[r, "U"'] & 2
  \end{tikzcd}
  \]
  since for any $\f\in\mc C$ we have natural equivalences
  \[ \mc C\pro(\Gamma_U\rg S,\f) \simeq \Gamma_U\rg S^\f \simeq \rg S^\f(U). \]
  Let then $V$ be the complement of $U$ in $S \simeq \Gamma\rg S^2$. By $\mc C\pro$ being extensive, for the above to be a pullback it suffices to show that we have a coproduct in $\mc C\pro$,
  \[ \Gamma_U\rg S + \Gamma_V\rg S \simeq \Gamma_S\rg S. \]
  Now for any $\f\in\mc C$, we have natural equivalences
  \begin{align*}
    \mc C\pro(\Gamma_U\rg S + \Gamma_V\rg S,\f)
    &\simeq \mc C\pro(\Gamma_U\rg S,\f) \times \mc C\pro(\Gamma_V\rg S,\f) \\
    &\simeq \rg S^\f(U) \times \rg S^\f(V) \\
    &\simeq \rg S^\f(S) \\
    &\simeq \mc C\pro(\Gamma_S\rg S,\f).
  \end{align*}
  The third equivalence holds since $\rg S^\f$ is a sheaf on $S$, and $U\coprod V = S$. Now the same equivalence holds for general $\Phi\in\mc C\pro$, since $\Phi\simeq\lt_{i\in I}\f_i$ is a limit of corepresentables and $\mc C\pro(-,\Phi) \simeq \lt_{i\in I}\mc C\pro(-,\f_i)$. This shows $\rg S \simeq \pf{\Gamma\rg S}$.
\end{proof}

\begin{remark}[Relation with Diers' spectrum]\label{diersspec}
  In fact, the profinite connected component $\pf\pi\Phi$ here can be viewed as the generalisation of the construction of Diers' spectrum (cf.~\citet{diers_spectra_1981}) in the higher categorical world of the following inclusion,
  \[ \Fun\lext(\mc C,\Ani) \hook \Fun\lex(\mc C,\Ani). \]
  For any $x\in\pf\pi\Phi$, we get a canonical natural transformation as follows,
  \[\begin{tikzcd}
    {\mc C} & {\sh(\pf\pi\Phi)} \\
    & \Ani
    \arrow["{\pf\Phi}", from=1-1, to=1-2]
    \arrow["\Phi"', from=1-1, to=2-2]
    \arrow[""{name=0, anchor=center, inner sep=0}, "\Gamma"', curve={height=8pt}, from=1-2, to=2-2]
    \arrow[""{name=1, anchor=center, inner sep=0}, "{x^*}", curve={height=-8pt}, from=1-2, to=2-2]
    \arrow[between={0.2}{0.8}, Rightarrow, from=0, to=1]
  \end{tikzcd}\]
  where $x^*$ is the induced pullback along $x$.
  The composite $\pf\Phi_x \coloneq x^*\pf\Phi$ computes the stalk of the sheaf model $\pf\Phi$ at $x$, and we get a natural transformation $\eta_x \colon \Phi \simeq \Gamma\pf\Phi \nt \pf\Phi_x$. By construction, $\pf\Phi_x$ belongs to $\Fun\lext(\mc C,\Ani)$, since both $\pf\Phi$ and the stalk functor $x^*$ are lextensive. The family $\set{\eta_x \colon \Phi \nt \pf\Phi_x}_{x\in\pf\pi\Phi}$ is the \emph{multi-reflection} of $\Phi$ in $\Fun\lext(\mc C,\Ani)$, which we will show as a consequence of the characterisation of the pro-\'etale site as profinite models in~\zcref{multireflection}.
\end{remark}

\section{Profinite models and the pro-\'etale site}\label{sec:charaterisesite}

In this section, we will upgrade the factorisation of lex functors on $\mc C$ established in~\zcref{extendinglextensive} to an \emph{equivalence} between the pro-\'etale site $\mc C\pro$ of $\mc C$ and the category of profinite \emph{lextensive} models of $\mc C$ in~\zcref{subsec:lextensiveproetalesite}. We will also see, in the case when $\mc C$ is positive, how this equivalence restricts to an equivalence between \emph{acyclic objects} in the pro-\'etale site and the category of profinite \emph{coherent} models of $\mc C$ in~\zcref{subsec:positiveproetalesite}.

\subsection{Profinite lextensive models classify the pro-\'etale site}\label{subsec:lextensiveproetalesite}

Fix a small lextensive category $\mc C$. We first introduce some terminology.

\begin{definition}[Lextensive profinite models]\label{lextensiveprofmodel}
  Let $S\in\Prof$. A \emph{lextensive $S$-model} of $\mc C$ is a lextensive functor 
  \[ \rg S \colon \mc C \to \sh(S). \]
  $\Mod^+_{\mc C}(S) \subseteq \Fun(\mc C,\sh(S))$ will denote the full subcategory of lextensive $S$-models of $\mc C$.
\end{definition}

\begin{remark}
  Note that if $\mc C$ is a 1-category, in~\zcref{lextensiveprofmodel} it does not matter whether we use the topos $\sh(S)$ or the 1-topos $\sh_{\le 0}(S)$, since such a functor is left exact and hence preserves $n$-truncated objects.
\end{remark}

\begin{remark}
  By construction $\Mod^+_{\mc C}(*) \simeq \Fun\lext(\mc C,\Ani)$, thus we will often use the former to denote the category of lextensive $\Ani$-models of $\mc C$.
\end{remark}

\begin{definition}[The total category of lextensive profinite models]\label{lextensivemodelfib}
  The construction that takes $S\in\Prof$ to the category $\Mod_{\mc C}^+(S)$ induces a functor
  \[ \Mod^+_{\mc C} \colon \Prof\op \to \Cat, \]
  which is obtained by pre-composition of inverse images induced by continuous maps in $\Prof$. We also denote the corresponding \emph{cartesian fibration} under the Grothendieck construction as follows,
  \[ \pf\pi \colon \Mod^+_{\mc C} \to \Prof. \]
  It has a fibrewise opposite cartesian fibration $\Prof^+_{\mc C} \coloneq (\Mod^+_{\mc C})\op$, which we write as
  \[ \pf\pi \colon \Prof^+_{\mc C} \to \Prof. \]
  The choice of the notation $\pf\pi$ will become clear in~\zcref{lextensiveclassifypro}.
\end{definition}

\begin{remark}[$\Mod_{\mc C}^+$ as a condensed category]\label{rem:modelsarecondensed}
    Let $\sh_+(\mc C)$ be the extensive sheaf topos on $\mc C$. By~\citet[Prop.~6.2.3.20]{lurie2009higher}, for any profinite sets $S$ we have a natural equivalence 
    \[ \Fun^*(\sh_+(\mc C),\sh(S)) \simeq \Fun\lext(\mc C,\sh(S)). \]
    This implies that $\Mod_{\mc C}^+ \simeq \Mod_{\sh_+(\mc C)}$. In particular, $\Mod_{\mc C}^+$, hence also $\Prof_{\mc C}^+$, are condensed categories (cf.~\zcref{condensedpoint}).
\end{remark}

\begin{remark}[Objects and maps in $\Prof^+_{\mc C}$]
  By construction, an object in the cartesian fibration $\Prof^+_{\mc C}$ is a pair $(S,\rg S)$, where $S\in\Prof$ and $\rg{S} \colon \mc C \to \sh(S)$ is a lextensive functor, equivalently it is a sheaf model of $\mc C$. A map in $\Prof^+_{\mc C}$ is a pair 
  \[ (f,f\up) \colon (S,\rg S) \to (T,\rg T), \]
  where $f \colon S \to T$ is a continuous map between profinite sets and $f\up \colon f^*\rg T \to \rg S$ is a morphism of lextensive $S$-models of $\mc C$. This construction is a higher categorical analogue of the \emph{ringed 1-topos} construction in~\citet{Hakim}, with rings replaced by lextensive models of a general lextensive category $\mc C$, though with 1-topoi restricted to profinite sets.
\end{remark}

Note that the construction in~\zcref{extendinglextensive} takes a pro-object in $\mc C\pro$ to an object in $\Prof_{\mc C}^+$ via the assignment $\Phi \mapsto(\pf\pi\Phi,\widehat{\Phi})$. We first want to show that this lifting construction extends to a functor $\pf{(-)} \colon \mc C\pro \to \Prof_{\mc C}^+$ over $\Prof$. However, to construct this functor, we need some preliminary observations. The following construction indicates the technical core that is going to be used later. Also note how it generalises \zcref{preservecoprodiffconnected}.
\begin{construction}\label{lem:relbccart}
    Let $\mc C$ and $\mc D$ be lextensive categories. Consider the following pullback of the cartesian fibration $\Prof_{\mc C}^+ \to \Prof$ along $\mc D\pro \to \Prof$,
    \[
    \begin{tikzcd}
      \mc Q \ar[r] \ar[d, "p"'] \ar[dr, pullback] & \Prof^+_{\mc C} \ar[d, "\pf\pi"] \\
      \mc D\pro \ar[r, "\pf\pi"'] & \Prof.
    \end{tikzcd}
    \]
    For $\Phi \in \mc D \pro$, recall from~\zcref{shapeasspectrum} that $B_{\Phi}$ is the Boolean algebra of complemented subobjects on $\Phi$. Now by construction, the fibre of $\mc Q$ over $\Phi$ is given by    
    \[ \mc Q_\Phi \simeq \Prof_{\mc C}^+(\pf\pi\Phi) \simeq \Fun\lext(\mc C,\sh(B_\Phi))\op, \]
    with the transport functors being induced by inverse images on sheaves over Boolean algebras. We want to embed $\mc Q$ in a larger fibration that has a convenient universal property. For this, let $\mc B$ be the full subcategory of the arrow category
    \[ \mc B \subseteq \Fun(\Delta^1,\mc D\pro) \]
    consisting of all the complemented monomorphisms. By evaluating at the end-point, we get the codomain functor
    \[ \partial_1 \colon \mc B \to \mc D\pro. \]
    Since $\mc D\pro$ is extensive, complemented monos in $\mc D\pro$ are closed under pullbacks. This implies that $\partial_1$ is a cartesian fibration. The fibre $\mc B_\Phi$ at $\Phi\in\mc D\pro$ then consists of monomorphisms $\Phi'\rightarrow \Phi$ such that there exists $\Phi''\in \mc D \pro$ with $\Phi'\amalg \Phi'' \simeq \Phi$ and $\Phi'\times_{\Phi}\Phi'' \simeq 0$. Thus, it is equivalent to the Boolean algebra $B_\Phi$ of complemented subobjects of $\Phi$.

    Now recall the relative exponentiation construction corresponding to the cartesian fibration $\partial_1$ from~\cite[\href{https://kerodon.net/tag/046N}{Tag 046N}]{kerodon}; here the relative exponential is stated for cocartesian fibrations, and we use its evident dual for cartesian fibrations:
    \[ p \colon \mc R \coloneq \Fun(\mc B/\mc D\pro,\mb S(\mc C)\op) \to \mc D\pro, \]
    where for readability we have written $\mb S(\mc C) \coloneq \Fun(\mc C,\Ani)$ for the covariant presheaf category on $\mc C$. By~\cite[\href{https://kerodon.net/tag/0472}{Tag 0472}]{kerodon}, since $\partial_1$ is a cartesian fibration, $p$ is a cocartesian fibration. By~\cite[\href{https://kerodon.net/tag/02TV}{Tag 02TV}]{kerodon}, the fibre $\mc R_{\Phi}$ at $\Phi\in\mc D\pro$ is then given by 
    \[ \mc R_\Phi \simeq \Fun(\mc B_\Phi,\mb S(\mc C)\op) \simeq \Fun(\mc C,\psh(B_\Phi))\op, \]
    and the transport along $f \colon \Phi \to \Psi$ in $\mc D\pro$ is given by the opposite of post-composition with the functor $- \circ f^* \colon \psh(B_\Phi) \to \psh(B_\Psi)$ restricting along the pullback $f^* \colon B_\Psi \to B_\Phi$,
    \[ \mc R_\Phi \simeq \Fun(\mc C,\psh(B_\Phi))\op \to \Fun(\mc C,\psh(B_\Psi))\op \simeq \mc R_\Psi. \]
    We may first restrict $\mc R$ to a cocartesian full subfibration $\mc R_{\sh} \subseteq \mc R$, by restricting the fibres to sheaf-valued functors $(\mc R_\sh)_\Phi \coloneq \Fun(\mc C,\sh(B_\Phi))\op \subseteq \mc R_\Phi$. Since each $f^* \colon B_\Psi \to B_\Phi$ is a morphism of sites, $- \circ f^*$ indeed preserves sheaves. Furthermore, the induced direct image $- \circ f^* \colon \sh(B_\Phi) \to \sh(B_\Psi)$ also has a left exact left adjoint, which is the inverse image induced by $f^*$. Thus by~\citet[Cor.~5.2.2.5]{lurie2009higher}, $\mc R_\sh$ is also a cartesian fibration over $\mc D\pro$. This means that $\mc Q$ is a cartesian subfibration $\mc Q \subseteq \mc R_\sh$, since on fibres we have
    \[ \mc Q_\Phi \coloneq \Fun\lext(\mc C,\sh(B_\Phi))\op \subseteq \Fun(\mc C,\sh(B_\Phi))\op \simeq (\mc R_\sh)_\Phi, \]
    and the transport functors for both $\mc Q$ and $\mc R_\sh$ by construction are given by post-composition with inverse images. In particular, this means $\mc Q \subseteq \mc R$ is a full subcategory over $\mc D\pro$.
\end{construction}

Note that $\mc R$ in~\zcref{lem:relbccart} is constructed via the relative exponential, so in particular has a useful universal property to define maps into it. The construction of the lifting $\pf{(-)}$ as a fully coherent functor then uses this universal property:

\begin{proposition}\label{prop:functoriallifting}
  The construction in~\zcref{extendinglextensive} induces a functor over $\Prof$ as below,
  \[
  \begin{tikzcd}
    \mc C\pro \ar[dr, "\pf\pi"'] \ar[rr, "\pf{(-)}"] & & \Prof^+_{\mc C} \ar[dl, "\pf\pi"] \\
    & \Prof. & 
  \end{tikzcd}
  \]
\end{proposition}
\begin{proof}
  The assignment of $\pf{(-)}$ on objects is determined by~\zcref{extendinglextensive}, and the difficulty is to produce a fully functorial construction of $\pf{(-)}$. We apply~\zcref{lem:relbccart} in the special case of $\mc C=\mc D$. In this case we have 
  \[ p \colon \mc Q \simeq \mc C\pro \times_{\Prof} \Prof_{\mc C}^+ \to \mc C\pro, \]
  and to construct the lift $\pf{(-)} \colon \mc C\pro \to \Prof^+_{\mc C}$, our goal is to find a section of $p$.

  For this task, we utilise the relative exponential $\mc R$ in~\zcref{lem:relbccart}. We may reformulate the lifting construction in~\zcref{extendinglextensive} into a composite functor
  \[
  \begin{tikzcd}
      \mc B \ar[r, "\partial_0"] & \mc C\pro \ar[r, "y"] & \mb S(\mc C)\op
  \end{tikzcd}
  \]
  where $y\Phi \coloneq \mc C\pro(\Phi,-)$ is the restricted covariant Yoneda embedding. In other words,
  \[ y\partial_0(U \hook \Phi) \simeq \mc C\pro(U,-). \]
  The universal property of relative exponentials~\cite[\href{https://kerodon.net/tag/02TP}{Tag 02TP}]{kerodon} gives a natural equivalence for any category $\mc X$ over $\mc C\pro$,
  \[ \Cat_\infty/\mc C\pro(\mc X,\mc R) \simeq \Cat_\infty(\mc X \times_{\mc C\pro} \mc B,\mb S(\mc C)\op). \]
  Taken $\mc X$ to be $\mc C\pro$ itself, we have $\mc C\pro \times_{\mc C\pro} \mc B \simeq \mc B$, thus the composite $y\partial_0$ induces a section of the fibration $\mc R$ under transpose,
  \[ \sigma \coloneq \qsi{y\partial_0} \colon \mc C\pro \to \mc R. \]
  By construction, $\sigma$ takes any $\Phi\in\mc C\pro$ exactly to the pair
  \[ \sigma(\Phi) \simeq (\Phi,\pf{\Phi}). \]
  Hence, it lands in $\mc Q$. This way, we can define the lift $\pf{(-)}$ as the following composition,
  \[
  \begin{tikzcd}
      \mc C\pro \ar[r, "\sigma"] \ar[dr, dashed, "\pf{(-)}"'] & \mc Q \simeq \mc C\pro \times_\Prof \Prof_{\mc C}^+ \ar[d] \\
      & \Prof_{\mc C}^+
  \end{tikzcd}
  \]
  By construction, the composite indeed agrees with the lifting construction in~\zcref{extendinglextensive} on objects, and lies over $\Prof$.
\end{proof}

To show that $\pf{(-)}$ provides an \emph{equivalence} between $\mc C\pro$ and $\Prof^+_{\mc C}$, we explicitly construct the inverse. By~\zcref{extendinglextensive}, the inverse should be given by global section:

\begin{proposition}
  By composing with the global sections functor $\Gamma \colon \sh(S) \to \Ani$ for each profinite set $S$, we have a functor over $\Prof$ as follows,
  \[
  \begin{tikzcd}
    \mc C\pro \ar[dr, "\pf\pi"'] & & \Prof^+_{\mc C} \ar[dl, "\pf\pi"] \ar[ll, "\Gamma"']  \\
    & \Prof. & 
  \end{tikzcd}
  \]
\end{proposition}
\begin{proof}
  To construct $\Gamma$, we utilise again the relative exponential given in~\zcref{prop:functoriallifting}, in this case with $\mc D = \Fin$. To notationally distinguish it from the construction in~\zcref{prop:functoriallifting}, here we use $\mb Q$, $\mb B$, and $\mb R$ to denote the specialisation of the various constructions in~\zcref{lem:relbccart}. The cartesian fibration $\mb Q \to \Prof$ we obtain in this case is nothing but $\pf\pi \colon \Prof_{\mc C}^+ \to \Prof$ itself. However, we can exploit the relative exponential in the proof of~\zcref{lem:relbccart}. In particular, in this case the cartesian fibration $\mb B \to \Prof$ is the fibration of clopen subsets of profinite sets; its relative exponential
  \[ p \colon \mb R \coloneq \Fun(\mb B/\Prof,\mb S(\mc C)\op) \to \Prof, \]
  as a cocartesian fibration, has the fibre over $S\in\Prof$ given by 
  \[ \mb R_S \simeq \Fun(B_S\op,\mb S(\mc C))\op \simeq \Fun(\mc C,\psh(B_S))\op. \]
  Note that we have a section $s \colon \Prof \to \mb B$, given by sending $S\in\Prof$ to the pair $(S,S)$. By the universal property of the relative exponential $\mb R$, it has an evaluation functor
  \[ \ev \colon \mb R \times_{\Prof} \mb B \to \mb S(\mc C)\op, \]
  which implies that we have a composite 
  \[ \Gamma \coloneq \ev \circ (\id\times s) \colon \mb R \simeq \mb R \times_{\Prof} \Prof \to \mb S(\mc C)\op \simeq \Fun(\mc C,\Ani)\op. \]
  Concretely, for any $S\in\Prof$ and $F \in \mb R_S \simeq \Fun(\mc C,\psh(B_S))\op$, its image is given by
  \[ \Gamma(F) \simeq F(-,S) \simeq \Gamma_S F. \]
  Hence, this composite is our desired construction $\Gamma$, and it restricts as follows to the full subcategory $\mb Q$,
  \[
  \begin{tikzcd}
      \mb Q \simeq \Prof_{\mc C}^+ \ar[d, hook] \ar[r, dashed, "\Gamma"] & \Fun\lex(\mc C,\Ani)\op \simeq \mc C\pro \ar[d, hook] \\
      \mb R \ar[r, "\Gamma"'] & \Fun(\mc C,\Ani)\op,
  \end{tikzcd}
  \]
  because composing with global section preserves left exact functors. It is straightforward to see that $\Gamma \colon \Prof_{\mc C}^+ \to \mc C\pro$ again lies over $\Prof$.
\end{proof}

We can now state the main result of this section:

\begin{theorem}\label{lextensiveclassifypro}
  Below we haven an adjoint equivalence over $\Prof$,
  \[\begin{tikzcd}
    {\mc C\pro} && {\Prof^+_{\mc C}} \\
    & \Prof.
    \arrow[""{name=0, anchor=center, inner sep=0}, "{\pf{(-)}}", curve={height=-12pt}, from=1-1, to=1-3]
    \arrow["{\pf\pi}"', from=1-1, to=2-2]
    \arrow[""{name=1, anchor=center, inner sep=0}, "\Gamma", curve={height=-12pt}, from=1-3, to=1-1]
    \arrow["{\pf\pi}", from=1-3, to=2-2]
    \arrow["\simeq"{description}, draw=none, from=0, to=1]
  \end{tikzcd}\]
\end{theorem}
\begin{proof}
  We will directly construct equivalences $\Gamma \circ \pf{(-)} \simeq \id$ and $\pf{(-)} \circ \Gamma \simeq \id$. To construct the former, recall the constructions in the proof of~\zcref{prop:functoriallifting}. The relative exponential $\mc R$ used there again has an evaluation functor
  \[ \ev \colon \mc R \times_{\mc C\pro} \mc B \to \Fun(\mc C,\Ani)\op. \]
  Recall that $\mc B \subseteq \Fun(\Delta^1,\mc C\pro)$ is the full subcategory of the arrow category on complemented subobjects. In particular, the constant arrow functor $\mc C\pro \to \Fun(\Delta^1,\mc C\pro)$ factors as $i \colon \mc C\pro \to \mc B$, which gives us a section of the cartesian fibration $\partial_1 \colon \mc B \to \mc C\pro$. Hence, by composition we get a map 
  \[ \tau \coloneq \ev \circ (\id\times i) \colon \mc R \simeq \mc R \times_{\mc C\pro} \mc C\pro \to \Fun(\mc C,\Ani)\op. \]
  By construction, for any $\Phi\in\mc C\pro$ and $F\in\mc R_S \simeq \Fun(\mc C,\psh(B_\Phi))\op$, 
  \[ \tau F \simeq F(-,\Phi) \simeq \Gamma F. \]
  Hence, to construct the equivalence $\Gamma \circ \pf{(-)} \simeq \id$, we need an equivalence $\tau \circ \sigma \simeq y$, where $y \colon \mc C\pro \simeq \Fun\lex(\mc C,\Ani)\op \hook \Fun(\mc C,\Ani)$ is the restricted Yoneda and $\sigma \colon \mc C\pro \to \mc R$ is the section we constructed before in~\zcref{prop:functoriallifting}. An equivalence $\tau \circ \sigma \simeq y$ gives us the desired equivalence since by the above computation, we have $\tau \circ \sigma \simeq y \circ (\Gamma\pf{(-)})$, and $y$ is fully faithful. Now recall that the section is constructed as $\sigma \simeq (\qsi{y\partial_0})$. By the universal property of relative exponential, we indeed have
  \[ \tau \circ \sigma \simeq \ev \circ (\id \times i) \circ \qsi{y\partial_0} \simeq y\partial_0 i \simeq y. \]
  Hence, this gives us an equivalence $\Gamma \circ \pf{(-)} \simeq \id$. 

  Our next step is to show that the inverse of the above equivalence $\id \simeq \Gamma \circ \pf{(-)}$ is a unit transformation in the sense of~\cite[Def.~5.2.2.7]{lurie2009higher}, so that they form an adjunction $\pf{(-)} \dashv \Gamma$ by~\cite[Prop.~5.2.2.8]{lurie2009higher}. Concretely, we need to show for any $\Phi\in\mc C\pro$ and $(S,\rg S) \in \Prof^+_{\mc C}$ that the unit induces an equivalence
  \[ \alpha \colon \Prof^+_{\mc C}((\pf\pi\Phi,\pf\Phi),(S,\rg S)) \to \mc C\pro(\Gamma\pf\Phi,\Gamma\rg S) \simeq \mc C\pro(\Phi,\Gamma\rg S). \]
  To show $\alpha$ is an equivalence, we consider the fibre over a continuous map $f \colon \pf\pi\Phi \to S$. On the left, since $\Prof^+_{\mc C}$ is a cartesian fibration, we have 
  \begin{align*}
      \Prof^+_{\mc C}((\pf\pi\Phi,\pf\Phi),(S,\rg S))_f
      &\simeq \Mod_{\mc C}(\pf\pi\Phi)(f^*\rg S,\pf\Phi) \\
      &\simeq \Fun\lex(\mc C,\sh(S))(\rg S,f_*\pf\Phi) \\
      &\simeq \int_{U\in B_S\op}\Fun\lex(\mc C,\Ani)(\Gamma_-\rg S,f\inv(U)) \\
      &\simeq \Fun(B_S,\mc C\pro)(f\inv(-),\Gamma_-\rg S).
  \end{align*}
  Here, by construction we have identified a clopen $f\inv(U)$ in $\pf\pi\Phi$ as a complemented subobject of $\Phi$ in $\mc C\pro$. Since the unit is built by evaluating the global complemented subobject, under the above equivalence, the unit is simply given by 
  \[ \ev_S \colon \Fun(B_S,\mc C\pro)(f\inv(-),\Gamma_-\rg S) \to \mc C\pro(\Phi,\Gamma\rg S). \]
  We may factor this map as follows. Let $\Delta\Gamma\rg S \colon B_S \to \mc C\pro$ be the constant functor on $\Gamma\rg S$. We first note that the canonical natural transformation below is pointwise monic
  \[ \Gamma_-\rg S \to \Delta\Gamma\rg S. \]
  At each $U\in B_S$, the component is the restriction map $\Gamma_U\rg S \to \Gamma\rg S$, which we have seen in the proof of~\zcref{extendinglextensive} is the coproduct inclusion of a complemented subobject. Hence, this is a monic natural transformation, and $\ev_S$ can be factorised as below,
  \[
  \begin{tikzcd}
      \Fun(B_S,\mc C\pro)(f\inv(-),\Gamma_-\rg S) \ar[dr, hook, "\ev_S"'] \ar[r, hook] & \Fun(B_S,\mc C\pro)(f\inv(-),\Delta\Gamma\rg S) \ar[d, "\simeq"] \\
      & \mc C\pro(\Phi,\Gamma\rg S).
  \end{tikzcd}
  \]
  The right vertical map is an equivalence since $S$ is the terminal object in $B_S$. Hence, we already get that $\ev_S$ is an embedding. Thus, to show that $\alpha$ is an equivalence, it suffices to show that $\ev_S$ is surjective on the fibre over $f$. For this task, consider a map $g \colon \Phi \to \Gamma\rg S$ in $\mc C\pro$. By~\zcref{shapeasspectrum}, $\pf\pi g = f$ if and only if for any $U\in B_S$, the following is a pullback,
  \[
  \begin{tikzcd}
      f\inv(U) \ar[d, hook] \ar[dr, pullback] \ar[r] & \Gamma_U\rg S \ar[d, hook] \\
      \Phi \ar[r, "g"'] & \Gamma\rg S.
  \end{tikzcd}
  \]
  This way, $g$ restricts to a natural transformation $f\inv(-) \to \Gamma_-\rg S$, whose evaluation at $S$ is given by $g$ itself. Hence, $\ev_S$ is also surjective on fibres over $f$, which implies $\alpha$ is an equivalence. This shows $\pf{(-)} \dashv \Gamma$.

  Finally, to show this is an adjoint equivalence, it suffices to show the induced counit $\epsilon \colon \pf{(-)}\circ\Gamma \nt \id$ is an equivalence. For this, recall from the proof of~\cite[Prop.~5.2.2.8]{lurie2009higher} that for any $(S,\rg S)$, its component at $\epsilon$ under the equivalence $\alpha$ is the identity,
  \[ \alpha(\epsilon_{(S,\rg S)}) \simeq \id_{\Gamma\rg S}. \]
  Thus under the previous argument, $\epsilon_{(S,\rg S)}$, represented by a natural transformation in $\Fun(B_S,\mc C\pro)$, takes $U\in B_S$ to the identity $\id \colon \Gamma_U\rg S \to \Gamma_U\rg S$. It follows that $\epsilon$ itself is an equivalence. Hence, $\pf{(-)} \circ \Gamma \simeq \id$ is an adjoint equivalence.
\end{proof}

We can now fulfil our promise in~\zcref{diersspec}, and show that this recovers Diers' multi-presentability for lextensive models:

\begin{corollary}\label{multireflection}
  The following fully faithful inclusion has a left multi-adjoint,
  \[ \Mod_{\mc C}^+(*)=\Fun\lext(\mc C,\Ani) \hook \Fun\lex(\mc C,\Ani). \]
  Concretely, for $\Phi\in\Fun\lex(\mc C,\Ani)$, the set of natural transformations $\set{\eta_x \colon \Phi \nt \pf\Phi_x}_{x\in\pf\pi\Phi}$ in~\zcref{diersspec} is the multi-reflection of $\Phi$ in $\Fun\lext(\mc C,\Ani)$: for any $M\in\Fun\lext(\mc C,\Ani)$, this family induces an equivalence 
  \[ \Fun\lex(\mc C,\Ani)(\Phi,M) \simeq \coprod_{x\in\pf\pi\Phi}\Fun\lext(\mc C,\Ani)(\pf\Phi_x,M). \]
\end{corollary}
\begin{proof}
  Under the equivalences in~\zcref{lextensiveclassifypro} we have
  \[ \Prof^+_{\mc C}\simeq\mc C\pro\simeq\Fun\lex(\mc C,\Ani)\op. \] 
  A lextensive functor $M\in\Fun\lext(\mc C,\Ani)$ corresponds to $(*,M)$ in $\Prof^+_{\mc C}$. Hence, we have
  \begin{align*}
      \Fun\lex(\mc C,\Ani)(\Phi,M)
      &\simeq \Prof^+_{\mc C}((*,M),(\pf\pi\Phi,\pf\Phi)) \\
      &\simeq \sum_{x\in\pi\Phi} \Prof_{\mc C}^+(*)(M,x^*\pf\Phi) \\
      &\simeq \coprod_{x\in\pf\pi\Phi} \Fun\lext(\mc C,\Ani)(\pf\Phi_x,M).
  \end{align*}
  The second equivalence holds since $\Prof_{\mc C}^+$ is a cartesian fibration, and the last equivalence is by definition.
\end{proof}

\subsection{Coherent profinite models classify the acyclic objects}\label{subsec:positiveproetalesite}

We furthermore consider the case when $\mc C$ is also bounded regular, viz.\ a small bounded positive category. In this case, we are concerned with \emph{coherent} models of $\mc C$ instead of lextensive models. For this, we introduce the notion of \emph{acyclic objects}:

\begin{definition}[Acyclic objects]
  A pro-object $\Phi\in \mc C\pro$ is \emph{acyclic}, if as a lex functor it is regular, i.e.\ preserves effective epimorphisms. The full subcategory of acyclic objects will be denoted as $\mc C\pro\acyc$, and by construction 
  \[ \mc C\pro\acyc \simeq \Fun\reg(\mc C,\Ani)\op. \]
\end{definition}

\begin{remark}[Acyclic as weakly projective objects]
  Equivalently, since effective epis in $\Ani$ are exactly surjections, $\Phi\in\mc C\pro$ is acyclic iff for any effective epi $\f \surj \p$ in $\mc C$ and any map $\Phi \to \p$, there exists a lift,
  \[
  \begin{tikzcd}
    & \f \ar[d, two heads] \\
    \Phi \ar[r] \ar[ur, dashed] & \p.
  \end{tikzcd}
  \]
In~\citet{lurie2018ultracategories} and \citet{stefanich_derived_2023} such object are called a \emph{weakly projective}. Note that this notion really is weaker than the notion of \emph{projective objects} as for a projective object $\Phi\in \mc C \pro$ there exists a lift for every epi in $\mc C \pro$ and not only in $\mc C$.
\end{remark}

Our first observation is that the lift operation $\pf{(-)}$ given in~\zcref{extendinglextensive} preserves the property of being regular. For this we need the following fact:

\begin{lemma}\label{complementedsubacyc}
  Let $\Phi\in\mc C\pro\acyc$ be an acyclic pro-object. If $U\in B_\Phi$, i.e.\ $U$ is a complemented subobject of $\Phi$, then $U$ is acyclic as well.
\end{lemma}
\begin{proof}
  Let $q \colon \f \surj \p$ be an effective epi in $\mc C$, and let $f \colon U \to \p$ be any arrow in $\mc C\pro$. Since $U\subseteq\Phi$ is complemented, it has a complement $V\subseteq\Phi$, and we have an induced map 
  \[ [f,!] \colon U+V \simeq \Phi \to \p + 1. \]
  By $\Phi$ being acyclic, we have a lift as follows,
  \[ 
  \begin{tikzcd}
    & \f + 1 \ar[d, two heads, "q + 1"] \\ 
    \Phi \ar[r, "{[f,!]}"'] \ar[ur, dashed, "h"] & \p + 1
  \end{tikzcd}
  \]
  We claim that $h$ must be of the form $[g,!]$ for some $g \colon U \to \f$. The map $g$ can be constructed by the following diagram,
  \[\begin{tikzcd}
    & \varphi & \\
    U & \psi & {\varphi+1} \\
    & \Phi & {\psi + 1}
    \arrow["q", two heads, from=1-2, to=2-2]
    \arrow[tail, from=1-2, to=2-3]
    \arrow["\lrcorner"{anchor=center, pos=0.125}, draw=none, from=1-2, to=3-3]
    \arrow["g", dashed, from=2-1, to=1-2]
    \arrow["f", from=2-1, to=2-2]
    \arrow[tail, from=2-1, to=3-2]
    \arrow["\lrcorner"{anchor=center, pos=0.125}, draw=none, from=2-1, to=3-3]
    \arrow[tail, from=2-2, to=3-3]
    \arrow["{q+1}", two heads, from=2-3, to=3-3]
    \arrow["h"{description, pos=0.3}, from=3-2, to=2-3]
    \arrow["{[f,!]}"', from=3-2, to=3-3]
  \end{tikzcd}\]
  By construction, both the bottom and right squares are pullbacks, thus by the universal property of the pullback, there is a unique arrow $g \colon U \to \f$ lifting $f$. This shows $U$ is also acyclic.
\end{proof}

In fact, we can see that $\mc C\pro\acyc$ also has disjoint and universal coproducts:

\begin{proposition}\label{acycextensive}
    The inclusion $\mc C\pro\acyc \subseteq \mc C\pro$ creates finite coproducts. In particular, $\mc C\pro\acyc$ is also extensive.
\end{proposition}
\begin{proof}
    The initial object $0\in\mc C\pro$ belongs to $\mc C\pro\acyc$ and hence is preserved under the inclusion. Given~\zcref{complementedsubacyc}, it suffices to note that if both $\Phi$ and $\Psi$ belong to $\mc C\pro\acyc$, so does $\Phi + \Psi \in \mc C\pro\acyc$.
\end{proof}

\begin{corollary}\label{acyclifttocoh}
  Let $\Phi \in \mc C\pro\acyc$ be an acyclic pro-object in $\mc C$. Then the lift $\pf\Phi \colon \mc C \to \sh(\pf\pi\Phi)$ constructed in~\zcref{extendinglextensive} also preserves effective epis, i.e.\ it is a coherent functor.
\end{corollary}
\begin{proof}
  Let $q \colon \f \surj \p$ be an effective epi in $\mc C$. By~\zcref{complementedsubacyc}, the following map is surjective for all $U\in B_\Phi$,
  \[ \pf\Phi^\f(U) \simeq \mc C\pro(U,\f) \surj \mc C\pro(U,\p) \simeq \pf\Phi^\p(U). \] 
  This, in particular, implies that $\pf\Phi^q \colon \pf\Phi^\f \surj \pf\Phi^\p$ is an epimorphism of sheaves.
\end{proof}

Following~\zcref{lextensiveprofmodel,lextensivemodelfib}, we define profinite models of a positive category $\mc C$ in exactly the same way as we did for lextensive models of a lextensive category:

\begin{definition}[Profinite coherent models and their total categories]\label{profinitemodel}
 Let $S\in\Prof$. A \emph{coherent $S$-model} of a positive category $\mc C$ is a coherent functor 
  \[ \rg S \colon \mc C \to \sh(S). \]
  $\Mod_{\mc C}(S) \subseteq \Fun(\mc C,\sh(S))$ will denote the full subcategory of coherent $S$-models of $\mc C$.
  The association $S \mapsto \Mod_{\mc C}(S)$ induces a cartesian fibration and a fibrewise opposite cartesian fibration
  \[ \pf\pi \colon \Mod_{\mc C} \to \Prof, \quad \pf\pi \colon \Prof_{\mc C} \to \Prof. \]
\end{definition}

\begin{remark}
    As in~\zcref{rem:modelsarecondensed}, both $\Mod_{\mc C}$ and $\Prof_{\mc C}$ are condensed categories, as $\Mod_{\mc C}\simeq\Mod_{\sh(\mc C)}$ for the sheaf topos $\sh(\mc C)$ with $\mc C$ equipped the coherent topology.
\end{remark}

\begin{remark}
  By construction, $\Mod_{\mc C} \subseteq \Mod^+_{\mc C}$ and $\Prof_{\mc C} \subseteq \Prof^+_{\mc C}$ are condensed full subcategories.
\end{remark}

In this case, the characterisation theorem will be easy, as we have dealt with all the relevant higher-categorical construction:

\begin{theorem}\label{coherentclassifyacycpro}
  The equivalence in~\zcref{lextensiveclassifypro} restricts to an equivalence between acyclic pro-objects of $\mc C$ and profinite models of $\mc C$,
  \[\begin{tikzcd}
    {\mc C\pro\acyc} && {\Prof_{\mc C}} \\
    & \Prof
    \arrow[""{name=0, anchor=center, inner sep=0}, "{\pf{(-)}}", curve={height=-12pt}, from=1-1, to=1-3]
    \arrow["{\pf\pi}"', from=1-1, to=2-2]
    \arrow[""{name=1, anchor=center, inner sep=0}, "\Gamma", curve={height=-12pt}, from=1-3, to=1-1]
    \arrow["{\pf\pi}", from=1-3, to=2-2]
    \arrow["\simeq"{description}, draw=none, from=0, to=1]
  \end{tikzcd}\]
\end{theorem}
\begin{proof}
  It suffices to show that $\pf{(-)}$ and $\Gamma$ restrict to the corresponding full subcategories. On the one hand, $\pf{(-)}$ takes acyclic objects to profinite models by~\zcref{acyclifttocoh}. On the other hand, the global sections functor $\Gamma \colon \sh(S) \to \Ani$ of any profinite set $S$ preserves epis. This follows since any profinite set being zero-dimensional implies that the sheaf topos $\sh(S)$ has homotopy dimension 0 (cf.~\citet[Thm.~7.2.3.6]{lurie2009higher}); and the global sections functor of a topos with homotopy dimension 0 preserves 0-connected morphisms, viz.\ effective epis (cf.~\citet[Lem.~7.2.1.7]{lurie2009higher}). Thus, by composing with $\Gamma$, it takes a coherent functor to a regular functor, which means it takes $(S,\rg S)\in\Prof_{\mc C}$ to an acyclic object $\Gamma_S\rg S \in \mc C\pro\acyc$. 
\end{proof}

\begin{corollary}
  For any small bounded positively coherent category $\mc C$, the following fully faithful inclusion has a left multi-reflection,
  \[ \Mod_{\mc C}(*)=\Fun\coh(\mc C,\Ani) \hook \Fun\reg(\mc C,\Ani). \]
\end{corollary}
\begin{proof}
  The same proof as in~\zcref{multireflection} works under~\zcref{coherentclassifyacycpro}. 
\end{proof}

\section{Categorical properties of profinite models}

Let $\mc C$ be a small lextensive category. We already know that $\mc C\pro$ is lextensive as well from~\zcref{proextensive}. In this section we are interested in characterising various limits and colimits in $\mc C\pro$ under the equivalence $\mc C\pro \simeq \Prof^+_{\mc C}$ given in~\zcref{lextensiveclassifypro}.

\subsection{Cofiltered limits}

The computation of cofiltered limits in $\Prof^+_{\mc C}$ is easy:

\begin{lemma}\label{cofilteredlimitsinProfmodel}
  For a cofiltered diagram $\set{(S_i,\rg{S_i})}_{i\in I}$ in $\Prof^+_{\mc C}$, its cofiltered limit is computed as follows,
  \[ \lt_{i\in I}(S_i,\rg{S_i}) \simeq (\lt_{i\in I}S_i,\rg{\lt_{i\in I}S_i}), \]
  where, if we denote the projections as $p_i \colon \lt_{i\in I}S_i \to S_i$, we have
  \[ \rg{\lt_{i\in I}S_i} \simeq \ct_{i\in I}p_i^*\rg{S_i}, \] and the filtered colimit is computed in $\Mod_{\mc C}^+(S)$, or, equivalently, in $\Fun(\mc C,\sh(S))$. 
\end{lemma}
\begin{proof}
  The fact that filtered colimits in $\Mod_{\mc C}^+(S)$ are the same as in the functor category follows from~\zcref{rem:modelsarecondensed} and~\citet[Prop.~6.2.3.20]{lurie2009higher}. Since $\Prof^+_{\mc C}$ is a cartesian fibration and the opposite fibration of $\Mod_{\mc C}$, for any $(T,\rg T)\in\Prof^+_{\mc C}$ we have the following natural equivalences,
  \begin{align*}
      \Prof^+_{\mc C}((T,\rg T),(\lt_{i\in I}S_i,\rg{\lt_{i\in I}S_i}))
      &\simeq \sum_{f:T \to \lt_{i\in I}S_i}\Prof^+_{\mc C}(*)(T,f^*\rg{\lt_{i\in I}S_i}) \\
      &\simeq \sum_{f:T \to \lt_{i\in I}S_i}\Mod^+_{\mc C}(*)(\ct_{i\in I}f^*p_i^*\rg{S_i},\rg T) \\
      &\simeq \lt_{i\in I}\sum_{p_i\circ f:T \to S_i}\Mod^+_{\mc C}(*)(f_i^*p_i^*\rg{S_i},T) \\
      &\simeq \lt_{i\in I}\Prof^+_{\mc C}((T,\rg T),(S_i,\rg{S_i})).
  \end{align*}
  This shows that this construction indeed computes the cofiltered limit $\lt_{i\in I}(S_i,\rg{S_i})$. 
\end{proof}

\subsection{Finite coproducts}\label{finitecoproductinprofmodel}

Finite coproducts in $\Prof^+_{\mc C}$ are easy to compute:

\begin{lemma}\label{finitecoproductin}
  For a finite family of objects $\set{(S_i,\rg{S_i})}_{i\in n}$ in $\Prof^+_{\mc C}$, we have
  \[ \coprod_{i\in n}(S_i,\rg{S_i}) \simeq (\coprod_{i\in n}S_i,\rg{\coprod_{i\in n}S_i}), \]
  where $\coprod_{i\in n}S_i$ is the disjoint union, and $\rg{\coprod_{i\in n}S_i}$ is the sheaf whose restriction on $S_i$ is $\rg{S_i}$. 
\end{lemma}
\begin{proof}
  The proof is completely similar to~\zcref{cofilteredlimitsinProfmodel}.
\end{proof}

\begin{remark}\label{coproductpullbackProfmodel}
    From the above description of finite coproducts, one can easily verify that $\Prof^+_{\mc C}$ is extensive, since a map 
    \[ f \colon (W,\rg W) \to (S+T,\rg{S+T}) \]
    necessarily splits $W$ into a union of clopen subsets $U+V = W$, with $\rg U = \rg W|_U$ and $\rg V = \rg W|_V$, such that the following will be a pullback,
    \[
    \begin{tikzcd}
      (U,\rg U) \ar[d, hook] \ar[r] \ar[dr, pullback] & (S,\rg S) \ar[d, hook] \\
      (W,\rg W) \ar[r, "f"'] & (S+T,\rg{S+T}).
    \end{tikzcd}
    \]
\end{remark}

\subsection{Covering from acyclic objects}

If $\mc C$ is a small bounded positive category, we ultimately care about the full subcategory $\mc C\pro\acyc \subseteq \mc C\pro$ due to~\zcref{coherentclassifyacycpro}. In this subsection, we review results obtained in~\citet{stefanich_derived_2023}, which generalise the 1-categorical treatment by~\citet{lurie2018ultracategories}. We record the relevant results below:

\begin{proposition}\label{prop:acyclicproperty}
    Let $\mc C$ be a small bounded regular category. The following holds:
    \begin{enumerate}
        \item $\mc C\pro\acyc \subseteq \mc C\pro$ is closed under cofiltered limits and small coproducts.
        \item Every object $\Phi\in\mc C\pro$ admits an effective epi $\Psi \surj \Phi$ from $\mc C\pro\acyc$.
    \end{enumerate}
\end{proposition}
\begin{proof}
    (1) holds by~\citet[Rem.~5.2.12]{stefanich_derived_2023}; (2) holds by~\citet[Prop.~5.2.14]{stefanich_derived_2023}. 
\end{proof}

\begin{remark}\label{acyclicextensive}
    By~\zcref{prop:acyclicproperty}(1), if $\mc C$ is in fact a small positive category, then as $\mc C\pro$ is extensive by~\zcref{proextensive}, so is $\mc C\pro\acyc$.
\end{remark}

\section{The pro-\'etale exodromy theorems}\label{sec:pro-etale}

After the characterisation of the pro-\'etale sites for both lextensive and positive categories via profinite models in~\zcref{sec:charaterisesite}, we show that the pro-\'etale exodromy theorems follow by a direct categorical argument. The proof strategy in this section is greatly inspired by~\citet{bruyn_condensed_2026}.

\subsection{The pro-\'etale exodromy for lextensive categories}

Let $\mc C$ be a small lextensive category. Recall from~\zcref{proextensive} that its pro-\'etale site $\mc C\pro$ is also lextensive. In this case, $\mc C\pro$ has an extensive topology as well. The goal of this subsection is to finally show that extensive sheaves on $\mc C\pro$ can be classified by the condensed category  $\Mod^+_{\mc C}$ of lextensive models of $\mc C$, following the tradition of more classical recovering results. 

\begin{theorem}[The pro-\'etale exodromy for lextensive categories]\label{exodromylextensive}
  Let $\mc E$ be a category with finite products. There is a canonical equivalence
  \[ \Ex \colon \sh_+(\mc C\pro;\mc E) \simeq \Fun\cont(\Mod^+_{\mc C},\Cond^+(\mc E)). \]
\end{theorem}
\begin{proof}
  By~\zcref{lextensiveclassifypro}, $\pf\pi \colon \mc C\pro \to \Prof$ is equivalent to the cartesian fibration $\Prof^+_{\mc C}$ over $\Prof$, thus it can be written as a coend,
  \[ \mc C\pro \simeq \int^{S\in\Prof} \Prof^+_{\mc C}(S) \times \Prof/S. \]
  Now we observe that 
  \begin{align*}
    \psh(\mc C\pro;\mc E)
    &\simeq \int_{S\in\Prof} \psh(\Prof_{\mc C}^+(S) \times \Prof/S;\mc E) \\
    &\simeq \int_{S\in\Prof} \Fun(\Mod^+_{\mc C}(S),\psh(\Prof/S;\mc E)).
  \end{align*}
  Denote this equivalence on the level of presheaves also as $\Ex$. By~\zcref{continuousfunctor} on continuous functors, it suffices to show for any presheaf $\mc F \colon \mc C\pro\op \to \mc E$ that it is a sheaf for the extensive topology iff for any $S\in\Prof$, $(\Ex\mc F)_S$ restricts to a functor mapping into extensive sheaves
  \[ (\Ex\mc F)_S \colon \Mod^+_{\mc C}(S) \to \sh_+(\Prof/S;\mc E). \]
  By construction, for any lextensive $S$-model $\rg S\in\Mod^+_{\mc C}(S)$,
  \[ (\Ex\mc F)_S(\rg S) \simeq \mc F(- \times_S \rg S), \]
  where for $f\colon T \to S$ in $\Prof/S$, we have 
  \[ T \times_S \rg S \simeq (T,f^*\rg S). \]
  On the one hand, if $\mc F$ is a sheaf, then for any finite coproduct $[f_i]_{i\in n} \colon \coprod_{i\in n}T_i\to S$ in $\Prof/S$, we have the following natural equivalences,
  \begin{align*}
    (\Ex\mc F)_S(\rg S)(\coprod_{i\in n}T_i)
    &\simeq \mc F((\coprod_{i\in n}T_i) \times_S \rg S) \\
    &\simeq \mc F(\coprod_{i\in n}T_i \times_S \rg S) \\
    &\simeq \prod_{i\in n}\mc F(T_i \times_S \rg S).
  \end{align*}
  This relies on the fact that the base change functor $- \times_S\rg S$ preserves finite coproducts. Hence $(\Ex\mc F)_S$ is a sheaf on $\Prof/S$ for the extensive topology, for all $S$. 
  
  On the other hand, suppose $(\Ex\mc F)_S$ is a sheaf on $\Prof/S$ with the extensive topology for all $S\in\Prof$. To show $\mc F$ is a sheaf, consider a coproduct family 
  \[ (S,\rg S) \coloneq \coprod_{i\in n}(S_i,\rg{S_i}). \]
  Then for any $i\in n$, by construction, we have 
  \[ (S_i,\rg{S_i}) \simeq S_i \times_S \rg S. \]
  This gives
  \begin{align*}
    \mc F(S,\rg S) 
    &\simeq (\Ex\mc F)_S(\rg S)(S) \\
    &\simeq (\Ex\mc F)_S(\rg S)(\coprod_{i\in n}S_i) \\
    &\simeq \prod_{i\in n}(\Ex\mc F)_S(\rg S)(S_i) \\
    &\simeq \prod_{i\in n}\mc F(S_i\times_S\rg S) \\
    &\simeq \prod_{i\in n}\mc F(S_i,\rg{S_i}),
  \end{align*}
  and further implies that $\mc F$ is a sheaf, which completes the proof.
\end{proof}

\begin{remark}[The inverse of the exodromy equivalence]\label{inverseofexodromy}
  Following the chain of equivalences in~\zcref{exodromylextensive}, given a continuous functor 
  \[ \mc G \colon \Mod^+_{\mc C} \to \Cond^+(\mc E), \]
  the corresponding pro-\'etale sheaf $\Ex\inv\mc G$ is simply given by 
  \[ (\Ex\inv\mc G)(S,\rg S) \simeq \mc G(\rg S)(S). \]
\end{remark}

\begin{remark}[A comparison with pro-\'etale exodromy in algebraic geometry]\label{rem:comparison}
  Given our version of the pro-\'etale exodromy theorem for lextensive categories, it is instructive to compare with the version of pro-\'etale exodromy in algebraic geometry as mentioned in~\zcref{subsubsec:grothendieckGalois}. There is a major difference between the two approaches: In this paper, we use the category of \emph{all} points of a lextensive category to recover its pro-\'etale sheaf topos; in algebraic geometry, for a scheme $X$ its Galois category $\mb{Gal}(X)$ does \emph{not} correspond to the total category of points of the \'etale topos of $X$, while instead it is the category of \emph{(locally) coherent points} (cf.~\citet[Def.~2.1.8]{bruyn_condensed_2026}). As mentioned in~\citet[Rem. 3.2.8]{bruyn_condensed_2026}, for \'etale exodromy it does not matter whether one uses $\Gal(X)$ or the condensed category of all points of $X$, given the conceptual completeness result in categorical logic; but the pro-\'etale exodromy theorem obtained in \citet{wolf2022pro} \emph{cannot} hold if we replace $\Gal(X)$ by the condensed category of all points.

  We emphasis here that using the condensed category of \emph{all} points is necessary for a pro-\'etale exodromy theorem in categorical logic that applies to every lextensive category as there are non-trivial lextensive categories with \emph{no} coherent points. We will come back to this discussion in~\zcref{sec:future}. Here we want to mention that considering \emph{extensive}, rather than \emph{coherent}, taking higher sheaves is of crucial importance for the validity of our pro-\'etale exodromy theorem using all points. As we will also see in~\zcref{exodromypretopos}, the version of pro-\'etale exodromy we can obtain for positive categories only classifies extensive sheaves.
\end{remark}

\subsection{For positively coherent categories}

As for lextensive categories, we have:

\begin{theorem}\label{exodromypretopos}
  Let $\mc E$ be a category with finite products. For a small (bounded) positively coherent category $\mc C$, there is a canonical equivalence 
  \[ \Ex \colon \sh_+(\mc C\acyc\pro;\mc E) \simeq \Fun\cont(\Mod_{\mc C},\Cond^+(\mc E)). \]
\end{theorem}
\begin{proof}
  Recall that by~\zcref{acyclicextensive} $\mc C\pro\acyc$ is also extensive. Hence, the same proof as in~\zcref{exodromylextensive} works with the equivalence provided in~\zcref{coherentclassifyacycpro}.
\end{proof}

\section{The \'etale exodromy theorems}

\subsection{For lextensive categories}

Let $\mc C$ be a small lextensive category. We are also interested in the full subcategory of \'etale sheaves on $\mc C$, viz.\ $\sh_+(\mc C;\mc E) \subseteq \sh_+(\mc C\pro;\mc E)$ of extensive sheaves, rather than just the pro-\'etale sheaves. We first observe the following:

\begin{lemma}\label{etaleascontinuousproetale}
  Let $\mc E$ be a compactly assembled presentable category. By left Kan extension along the Yoneda embedding $\mc C\op \hook \mc C\pro\op$, there is a fully faithful embedding 
  \[ \lan_{\yon} \colon \sh_+(\mc C;\mc E) \hook \sh_+(\mc C\pro;\mc E). \]
  The essential image consists of the pro-\'etale sheaves that preserve filtered colimits, which we write as follows,
  \[
  \begin{tikzcd}
    \sh_+(\mc C;\mc E) \ar[r, "\lan_{\yon}", "\simeq"'] & \sh_+\cont(\mc C\pro;\mc E) \ar[r, hook] & \sh_+(\mc C\pro;\mc E).
  \end{tikzcd}
  \]
\end{lemma}
\begin{proof}
  Given a presheaf $F\in\psh(\mc C;\mc E)$, its left Kan extension is computed as follows,
  \[
  \begin{tikzcd}
    \mc C\op \ar[d, hook, "\yon"'] \ar[r, "F"] & \mc E \\
    \mc C\pro\op \simeq \Ind(\mc C\op) \ar[ur, dashed, "\lan_\yon F"']
  \end{tikzcd}
  \]
  In this case, $\lan_\yon F$ preserves finite products iff $F$ preserves finite products, since filtered colimits commute with finite products in both $\Ind(\mc C\op)$ and $\mc E$, by assumption that $\mc E$ is compactly generated. 
\end{proof}

\begin{remark}\label{rem:more-general-continuous-pro}
    The above proof evidently only depends on the fact that finite products commutes with filtered colimits. Hence, the claim also works more generally when the sheaf condition involved is any finite limit condition, e.g.\ in the case of truncated sheaves. 
    Then the filtered colimit preserving sheaves on the pro-category are also called \emph{continuous} pro-\'etale sheaves.
\end{remark}

\begin{theorem}\label{etexodromylextensive}
  Let $\mc C$ be a small lextensive category. For any compactly assembled category $\mc E$, the pro-\'etale exodromy equivalence in~\zcref{exodromylextensive} restricts to an equivalence
  \[ \Ex\et \colon \sh_+(\mc C;\mc E) \simeq \Fun\cont(\Mod^+_{\mc C},\uv{\mc E}). \]
\end{theorem}
\begin{proof}
  The general case for assembled generated categories follows from the case for $\Ani$ (cf. the proof of~\citet[Thm.~3.2.6]{bruyn_condensed_2026}). Hence, it suffices to show the case for $\mc E = \Ani$. We first show that the pro-\'etale exodromy functor restricts to the corresponding full subcategories as below,
  \[\begin{tikzcd}
    {\sh_+(\mc C)} & {\Fun\cont(\Mod^+_{\mc C},\uv{\Ani})} \\
    {\sh_+(\mc C\pro)} & {\Fun\cont(\Mod^+_{\mc C},\Cond^+(\Ani))}.
    \arrow["{{\Ex\et}}", dashed, from=1-1, to=1-2]
    \arrow["{{\lan_\yon}}"', hook, from=1-1, to=2-1]
    \arrow["{{\lan_{\iota\op}}}", hook, from=1-2, to=2-2]
    \arrow["\Ex"', "\simeq", from=2-1, to=2-2]
  \end{tikzcd}\]
  By~\zcref{smallcondintobigcond}, the right vertical inclusion consists of those functors which land in those sheaves preserving filtered colimits. By~\zcref{exodromylextensive}, given $\mc F\in\sh_+(\mc C)$, $\Ex\lan_\yon\mc F$, when evaluating on $(S,\rg S)\in\Mod_{\mc C}^+$, is given by
  \[ (\Ex\lan_\yon\mc F)(\rg S) \cong (\lan_\yon\mc F)(- \times_S \rg S). \]
  But this functor trivially preserves filtered colimits: $- \times_S \rg S$ does so by the computation in~\zcref{cofilteredlimitsinProfmodel}, and $\lan_\yon\mc F$ does so by~\zcref{etaleascontinuousproetale}. Thus, to show that $\Ex\et$ is an equivalence, it suffices to show that for any pro-\'etale sheaf $\mc F\in\sh_+(\mc C\pro)$, if $\Ex\mc F$ lands in the essential image of the inclusion 
  \[ \Fun\cont(\Mod^+_{\mc C},\uv{\Ani}) \hook \Fun\cont(\Mod^+_{\mc C},\Cond^+(\Ani)), \] 
  then $\mc F$ preserves filtered colimits. For this purpose, suppose we have 
  \[ (S,\rg S) \simeq \lt_{i\in I}(S_i,\rg{S_i}) \]
  for some cofiltered diagram $I$ in $\Prof^+_{\mc C}$. By~\zcref{cofilteredlimitsinProfmodel}, this means $S \simeq \lt_{i\in I}S_i$ in $\Prof$, and that $\rg S \simeq \ct_{i\in I}p_i^*\rg{S_i}$, where $p_i \colon S \to S_i$ is the canonical projection map. Suppose that $\Ex\mc F \simeq \lan_{\iota\op}\mc G$. We have the following direct computation,
  \begin{align*}
    \mc F(S,\rg S)
    & \simeq (\lan_{\iota\op}\mc G)_S(\rg S)(S) \\
    & \simeq \Gamma\mc G_S(\rg S) \\
    & \simeq \Gamma\mc G_S(\ct_{i\in I}p_i^*\rg{S_i}) \\
    & \simeq \Gamma\ct_{i\in I}\mc G_S(p_i^*\rg{S_i}) \\
    & \simeq \ct_{i\in I}\Gamma\mc G_S(p_i^*\rg{S_i}) \\
    & \simeq \ct_{i\in I}\Gamma\mc G_{S_i}(\rg{S_i}) \\
    & \simeq \ct_{i\in I}\mc F(S_i,\rg{S_i}).
  \end{align*}
  The first isomorphism holds by~\zcref{inverseofexodromy}; the second holds by the computation of $\lan_{\iota\op}$ in~\zcref{smallcondintobigcond}; the third holds by construction; the forth holds by~\zcref{techlemma}; the fifth holds since $\sh(S)$ is a strongly compact topos, i.e.\ the global section $\Gamma$ commutes with filtered colimits (cf.~\citet[Cor.~7.3.4.12]{lurie2009higher}); the sixth holds by construction; the last holds by~\zcref{inverseofexodromy} again. This shows that $\mc F$ is an \'etale sheaf.
\end{proof}

\begin{remark}
  Explicitly, it is not hard to see that for $\mc F \in \sh_+(\mc C)$, $\rg S \in \Mod^+_{\mc C}(S)$, and $U\in\Prof(S,2)$, the \'etale-exodromy explicitly is given by the following formula,
  \[ (\Ex\et\mc F)_S(\rg S)(U) \coloneq \ct_{x\in\rg S^\f(U)}\mc F\f. \]
\end{remark}

\begin{remark}
  Compare that in the scheme case we would need Postnikov-completeness. Here, the sheaf condition only is about finite products which already commute with filtered colimits. However, we will need Postnikov-completeness for the \'etale exodromy for positive categories.
\end{remark}

\subsection{For positively coherent categories}

Now, let $\mc C$ be a small bounded positively coherent category. Recall that $\mc C\pro$ is again positively coherent, thus we view both of them as a site with the coherent topology. To show the \'etale exodromy theorem, we first observe the following lemma:

\begin{lemma}\label{comparisonacyc}
  The canonical inclusion $\mc C\pro\acyc \hook \mc C\pro$ induces a unique topology on $\mc C\pro\acyc$ both for the regular and the coherent topology on $\mc C \pro$ such that
  \[ \sh\hyp_{(r)}(\mc C\pro;\mc E) \simeq \sh\hyp_{(r)}(\mc C\pro\acyc;\mc E). \]
  Hence, in particular, the above equivalence also holds for all $n$-truncated sheaves.
\end{lemma}
\begin{proof}
  This is a direct consequence of~\zcref{prop:acyclicproperty}(2) and~\citet[Cor.~A.7]{Aoki_2023}.
\end{proof}

We also observe the following technical lemma, which we prove in~\zcref{app:acycdescent}. Recall that we use $\sh\cont$ to denote continuous sheaves, viz.\ those that preserve filtered colimits:
\begin{lemma}\label{descentforacyc} 
    The inclusion $\sh(\mc C \pro \acyc)\subset \sh_+(\mc C \pro \acyc)$ induces an equivalence on the full subcategories of $n$-truncated continuous sheaves for any $k\in\N$,
    \[ \sh\cont_{\le k}(\mc C\pro\acyc) \simeq \sh\cont_{+,\le k}(\mc C\pro\acyc). \]
\end{lemma}

\begin{theorem}\label{etexodromypretopos}
  Let $\mc C$ be a small bounded positive category. For any $k\in\N$, we have 
  \[ \Ex\et_{\le k} \colon \sh_{\le k}(\mc C) \simeq \Fun\cont(\Mod_{\mc C},\uv{\Ani}_{\le k}). \]
  In particular, for $\mc E$ a compactly assembled presentable category, there is an equivalence for \'etale exodromy
  \[ \Ex\et \colon \sh\post(\mc C;\mc E) \simeq \Fun\cont(\Mod_{\mc C},\uv{\mc E}). \]
\end{theorem}
\begin{proof}
  As in the proof of~\citet[Thm.~3.2.6]{bruyn_condensed_2026}, the claim on \'etale exodromy for $\mc E$-valued Postnikov-complete sheaves follows from the claim for truncated sheaves. For $k \in \N$, we observe the following equivalences, where $\sh\cont$ denote sheaves that preserves filtered colimits:
  \begin{align*}
    \sh_{\le k}(\mc C)
    & \simeq \sh_{\le k}\cont(\mc C\pro) \\
    & \simeq \sh_{\le k}\cont(\mc C\pro\acyc) \\
    & \simeq \sh_{+,\le k}\cont(\mc C\pro\acyc) \\
    & \simeq \Fun\cont(\Mod_{\mc C},\uv{\Ani}_{\le k}).
  \end{align*}
  The first equivalence holds by a similar argument as in~\zcref{etaleascontinuousproetale}, where the \v{C}ech descent for $n$-truncated sheaves is a finite limit condition hence still commutes with filtered colimits (cf.~\zcref{rem:more-general-continuous-pro}); the second holds by~\zcref{comparisonacyc}; the third holds by~\zcref{descentforacyc}; and the last equivalence holds by the same proof as in~\zcref{etexodromylextensive}, using~\zcref{exodromypretopos}.
\end{proof}

\section{Related work and future directions}\label{sec:future}

We finish the main part with comparing the exodromy theorems for categorical logic obtained in this paper with the exodromy results in algebraic geometry as mentioned in~\zcref{subsubsec:grothendieckGalois}. We will, in particular, mention some future directions that require further investigation.

\subsection{All points vs.\ coherent points}

Recall from~\zcref{rem:comparison} that a major difference between the exodromy theorems in this paper and the ones in algebraic geometry is that we use the condensed category of \emph{all} points of a lextensive or positive category, instead of their \emph{coherent} points. We first emphasis that, to obtain a general pro-\'etale or \'etale exodromy theorem that works for all lextensive or (bounded) positive categories, we cannot always choose the condensed category of coherent points to recover the sheaf topos. The main reason is that there are non-trivial lextensive or positive categories with \emph{no} coherent points. 

For simplicity, let $\mc X$ be a coherent 1-topos, viz.\ the classifying 1-topos of a first-order theory. A coherent point of $\mc X$ corresponds to a geometric morphism $f \colon \Set \to \mc X$, whose inverse image preserves coherent objects. Since the full subcategory of coherent objects in $\Set$ is simply the category $\Fin$ of finite sets, a coherent point then corresponds to a coherent functor
\[ F \colon \mc X_{\mr{coh}} \to \Fin, \]
where $\mc X_{\mr{coh}}$ is the full subcategory of coherent objects of $\mc X$. From a logical perspective, such a functor corresponds to a \emph{finite} model of a first-order theory, in the sense that $F$ interprets every formula to a finite set. There are many common first-order theories without any finite model. 

\begin{example}[A first-order theory with no finite models]
  A simple example is the theory of \emph{fields with characteristic 0}. As mentioned in~\zcref{rem:disjunctivetheory}, this theory is in fact disjunctive, and thus the category of fields with characteristic 0 is indeed the category of extensive points of a lextensive 1-category (cf.~\citet[\S4.2]{di2025logic}). However, there are no finite fields with characteristic 0, thus this theory has no coherent points at all. 
\end{example}

Thus, for a general conceptual completeness type of result in categorical logic, it is necessary to use the condensed category of all points to recover the pro-\'etale and \'etale sheaves. However, the development in algebraic geometry also suggests that, in special cases as the coherent \'etale topos for a quasi-compact quasi-separated scheme, it suffices to use the condensed category of coherent points. In fact, the pro-\'etale exodromy theorem obtained in~\citet{wolf2022pro} as mentioned in~\zcref{subsubsec:grothendieckGalois} is in some sense more natural than the pro-\'etale exodromy theorem we obtain for bounded positive categories in~\zcref{exodromypretopos}, since the former classifies pro-\'etale sheaves for the \emph{coherent} topology, while we are only able to classify sheaves for the \emph{extensive} topology. Hence, it will be extremely interesting to \emph{classify} those first-order theories where their condensed categories of coherent points suffice for a reconstruction theorem, which will also bring the development in algebraic geometry and categorical logic much closer.

\subsection{Homotopy types for schemes and geometry for categorical logic}
In the context of algebraic geometry, the (pro-)\'etale exodromy theorems indeed upgrade the monodromy results stated in \zcref{subsubsec:grothendieckGalois}: The homotopical information stored by the \'etale shape $\Pi\et_{\infty}(X)$ can be recovered from the Galois category $\Gal(X)$. More precisely, $\Pi\et_{\infty}(X)$ is obtained via localisation which formally inverts all morphisms in the profinite category $\Gal(X)$; see~\citet[Thm. 12.5.1]{barwick2018exodromy}. Viewing $\Gal(X)$ as a condensed category, a similar localisation procedure can be done internally to the condensed world. This results in the \emph{condensed homotopy type} of a scheme $X$, denoted by $\Pi_{\infty}^{\text{cond}}(X)\in \Cond(\Ani)$, which satisfies a monodromy result with respect to \emph{locally weakly constant sheaves} in the pro-\'etale $\infty$-topos; see~\citet{haine_condensed_2025} for a detailed account. The condensed anima $\Pi_{\infty}^{\text{cond}}(X)$ admits \emph{condensed homotopy groups} $\pi_n^{\text{cond}}(X,\widebar{x})$.  In \citet{haine_condensed_2025} it is shown that one cannot only recover the \'etale shape $\Pi\et_{\infty}(X)$ from $\Pi_{\infty}^{\text{cond}}(X)$, but also the \emph{pro-\'etale fundamental group} $\pi_{1}^{\text{pro\'et}}(X,\widebar{x})$, cf.~\citet{BhattScholze2015}, from $\pi_1^{\text{cond}}(X,\widebar{x})$ as a consequence of the above mentioned monodromy result. This justifies to take the condensed homotopy groups for defining \emph{higher pro-\'etale homotopy groups}, which didn't find an appropriate definition outside the world of condensed mathematics. One can say that condensed mathematics, combining the worlds of algebra and topology, opens up a unified approach of defining refined homotopy theoretical invariants carrying additional topological data.

Once a more direct comparison with the exodromy theorems in algebraic geometry is obtained, we could furthermore develop the \emph{geometry} of (higher) first-order theories in the condensed formalism, especially by studying the (higher) \emph{homotopy types} of first-order theories via their condensed categories of models, following the work in algebraic geometry by~\citet{haine_condensed_2025}. The ultimate goal is to understand the classical results in model theory with a geometric language, and advance its studies with the powerful modern tools boxes from homotopy theory and higher category theory. First steps into that direction are by Haine, Damaj and Zhang in forthcoming work. They announce to prove that for a complete first order theory $T$, its Lascar group $\Gal_L(T)$ (as a condensed group) is isomorphic to the fundamental group of the condensed classifying anima of the category of condensed models $\Mod_T$ of $T$. Here $\Mod_T$ is defined as the condensed category of points of the classifying $\infty$-topos of $T$, see~\citet[Exm.~0.2]{haine2026classifying}, and thus the equivalent of the categories of models defined in \zcref{sec:charaterisesite}.

\appendix

\section{Continuous functors preserve filtered colimits}\label{app:continuousfunctor}

Let $\mc G \colon \Mod_{\mc X} \to \uv{\Ani}$ be a continuous functor. We first note that to show $\mc G$ preserves filtered colimits in each fibre, it suffices to show continuity for the global section:

\begin{lemma}
    $\mc G$ preserves filtered colimits in each fibre if and only if it does so on the global section,
    \[ \mc G_* \colon \Mod_{\mc X}(*) \to \Ani. \]
\end{lemma}
\begin{proof}
    For a general profinite set $S$, we may look at the following diagram,
    \[
    \begin{tikzcd}
    \Mod_{\mc X}(S) \ar[d, tail, "\pair{x^*}_{x\in S}"'] \ar[r, "\mc G_S"] & \sh(S) \ar[d, tail, "\pair{x^*}_{x\in S}"] \\
    \prod_{x\in S}\Mod_{\mc X}(*) \ar[r, "\prod_{x\in S}\mc G_*"'] & \prod_{x\in S}\Ani.
    \end{tikzcd}
    \]
    The vertical maps are induced by taking stalks at points in $S$, and the diagram commutes by the fact that $\mc G$ is continuous. The vertical maps preserve filtered colimits and are conservative, 
    since $\sh(S)$ is a hypercomplete coherent topos, and by~\citet[A.4]{lurie2018spectral} it has enough points. Thus $\mc G_S$ preserves filtered colimits if $\mc G_*$ preserves them. 
\end{proof}

To show that $\mc G_*$ preserves filtered colimits, we recall that every (small) filtered category admits a cofinal functor from a directed poset (cf.~\citet[Prop.~5.3.1.18]{lurie2009higher}), thus it suffices to consider diagrams from directed posets. To show that such directed colimits are preserved by $\mc G_*$, our approach is to lift such a diagram to one over a \emph{profinite set}, so that the operation of taking the categorical colimit can be realised as \emph{topological convergence} over some stalks. By the continuity of $\mc G$, we may then try to conclude that this colimit is preserved.

For any directed poset $I$, let $\mc P_\omega(I)$ be the poset of finite subsets of $I$. It can be used to construct a basis for the profinite set $2^I$ equipped with the product topology. For any $A\in\mc P_\omega(I)$, we have the discrete space $2^A$ with a continuous surjection
\[ \pi_A \colon 2^I \surj 2^A, \quad \pi_A(U) = U \cap A. \]
For any point $B\in 2^A$, it thus induces a clopen subset of $2^I$,
\[ \alpha_{A,B} \coloneq \pi_A\inv(\set{B}) = \scomp{U\in 2^I}{U \cap A = B}. \]
It is not hard to see that such a family $\set{\alpha_{A,B}}_{B\subseteq A\in\mc P_\omega(I)}$ forms a basis of $2^I$.

$\mc P_\omega(I)$ itself is also a directed poset ordered by inclusion. In fact, any diagram on $I$ can be equivalently turned into a diagram on $\mc P_\omega(I)$, without changing the colimit:

\begin{lemma}\label{lem:cofinalfromPomega}
    There is a monotone cofinal map $q \colon \mc P_\omega(I) \to I$.
\end{lemma}
\begin{proof}
    We can inductively construct a map $q \colon \mc P_\omega(I) \to I$ as follows:
    \begin{itemize}
      \item choose an arbitrary point $q(\emp)\in I$;
      \item for a non-empty $A\in\mc P_\omega(I)$, choose $q(A)$ as a cone of the finite set $\set{i,q(A\backslash\set{i})}_{i\in A}$. 
    \end{itemize}
    This way, the map $q \colon \mc P_\omega(I) \to I$ is monotone and cofinal, since for any $i\in I$ by construction the set $\scomp{A\in\mc P_\omega(I)}{i \le q(A)}$ is non-empty and upward closed.
\end{proof}

Hence, directed colimits on $I$ can be equivalently transferred to directed colimits on $\mc P_\omega(I)$. To this end, suppose we have a diagram $M_\cha$ indexed by $\mc P_\omega(I)$ with colimit $M$,
\[ M_\cha \colon \mc P_\omega(I) \to \Mod_{\mc X}(*), \quad M \coloneq \ct_{A\in\mc P_\omega(I)}M_A. \]
For any $A\in\mc P_\omega(I)$, we will write the component map as 
\[ e_A \colon M_A \to M. \]

To lift this diagram to $2^I$, we use the projection map $\pi_A$ for any $A\in\mc P_\omega(I)$ introduced above. Since $2^A$ is discrete, we have $\sh(2^A) \simeq \prod_{B\in 2^A}\Ani$, and in particular, 
\[ \Mod_{\mc X}(2^A) \simeq \prod_{B\subseteq A} \Mod_{\mc X}(*). \]
We may then construct $\qsi M_A \in \Mod_{\mc X}(2^I)$, as follows,
\[ \qsi M_A \coloneq \pi_A^*((M_B)_{B\subseteq A}). \]
This construction is functorial in $A$, thus we get a diagram $\qsi M_\cha \colon \mc P_\omega(I) \rightarrow \Mod_{\mc X}(2^I)$. 

For any topological space $X$, we use $\Delta_X$ to denote the functor $\Mod_{\mc X}(*)\rightarrow \Mod_{\mc X}(2^1)$ induced by the constant sheaf functor, which is the inverse image corresponding to the terminal geometric morphism $\sh(X) \to \Ani$, under postcomposition. This way, $\Delta_{2^I}M$ also belongs to $\Mod_{\mc X}(2^I)$, and in fact it is again a cocone of $\qsi M_\cha$:

\begin{lemma}
    We have a cocone $\qsi M_\cha \to \Delta_{2^I}M$ in $\Mod_{\mc X}(2^I)$.
\end{lemma}
\begin{proof}
    Note that $\Delta_{2^I} \simeq \pi_A^*\Delta_{2^A}$, and evidently we have a map in $\Mod_{\mc X}(2^A)$
    \[ (e_B)_{B\subseteq A} \colon (M_B)_{B\subseteq A} \to (M)_{B\subseteq A} \simeq \Delta_{2^A}M. \]
    Hence, by applying $\pi_A^*$, we get $\qsi M_A \to \Delta_{2^I}M$, and verifying this is a cocone is straightforward by construction. 
\end{proof}

To show that this cocone $\qsi M_\cha \to \Delta_{2^I}M$ translates the categorical colimit in the global section $\Mod_{\mc X}(*)$ to topological convergence over the space $2^I$, we observe some basic facts about it. Let us also write the colimit of $\qsi M_\cha$ as $\qsi M \coloneq \ct_{A\in\mc P_\omega(I)}\qsi M_A$. The following shows that the colimit $\qsi M$ can be seen as a continuous deformation from all the components $M_A$ to $M$ over $2^I$:

\begin{lemma}\label{lem:propertiesofextension}
    The following holds:
    \begin{enumerate}
        \item Let $B \subseteq A \in \mc P_\omega(I)$. Locally over the clopen subset $\alpha_{A,B}$ in $2^I$, $\qsi M_A$ is constant, 
        \[ \qsi M_A|_{\alpha_{A,B}} \simeq \Delta_{\alpha_{A,B}}M_B. \]
        \item At $\infty \coloneq I \in 2^I$ and $A\in\mc P_\omega(I) \subseteq 2^I$, the stalks of $\qsi M\in \Mod_{\mc X}(2^I)$, i.e. the images under
        $$A^*\colon \Mod_{\mc X}(2^I)\rightarrow \Mod_{\mc X}(*), \text{ and } A^*\colon \Mod_{\mc X}(2^I)\rightarrow \Mod_{\mc X}(*),$$
        are given by
        \[ \infty^*\qsi M \simeq M, \quad A^*\qsi M \simeq M_A. \] 
    \end{enumerate}
\end{lemma}
\begin{proof}
    For (1), recall that by construction $\qsi M_A \simeq \pi_A^*((M_B)_{B\subseteq A})$. Since $\alpha_{A,B}$ is the inverse image of $\pi_A$ on $\set{B}$, we must have
    \[ \qsi M_A|_{\alpha_{A,B}} \simeq \Delta_{\alpha_{A,B}}M_B. \]

    For (2), note first that $U^*\Delta_{2^I}M \simeq M$ for any point $U \in 2^I$, since $\Delta_{2^I}M$ is the constant sheaf. Since taking stalks commutes with any colimit, we may also compute that 
    \[ \infty^*\qsi M \simeq \ct_{A\in\mc P_\omega(I)}\infty^*\qsi M_A \simeq \ct_{A\in\mc P_{\omega}(I)}M_A \simeq M. \]
    The fact that $\infty^*\qsi M_A \simeq M_A$ follows from the fact that $\infty \in \alpha_{A,A}$, 
    and by (1), $\qsi M_A$ on $\alpha_{A,A}$ is the constant sheaf $\Delta_{\alpha_{A,A}}M_A$. Similarly, we can compute that
    \[ A^*\qsi M \simeq \ct_{B\in\mc P_\omega(I)}A^*\qsi M_B \simeq \ct_{B\in\mc P_{\omega}(I)}M_{A\cap B} \simeq M_A. \]
    Again, the second equivalence holds because for any $B\in\mc P_\omega(I)$, $A\in\alpha_{B,A\cap B}$, thus the stalk of $\qsi M_{B}$ on $A$ is $M_{A\cap B}$ by (1). 
\end{proof}

\begin{proof}[Proof of~\zcref{techlemma}]
    We wish to show that the canonical map 
    \[ \iota \colon \ct_{A\in\mc P_\omega(I)}\mc G_*(M_A) \to \mc G_*(M) \]
    is an equivalence of anima. We show the equivalence on the level of fibres. Let us fix some point $x\in\mc G_*(M)$. We may define the fibre product component-wise as
    \[ X_{A,x} \coloneq \mc G_*(M_A) \times_{\mc G_*(M)} \set{x}, \]
    and since fibre products commute with directed colimits, we have
    \[ X_x \coloneq \ct_{A\in\mc P_{\omega}(I)}X_{A,x} \simeq (\ct_{A}\mc G_*(M_A)) \times_{\mc G_*(M)}\set{x}, \]
    which is the fibre of $\iota$ at $x$. Our goal is thus to show that $X_x$ is contractible.
    
    Take the uniquely induced map $\qsi M \to \Delta_{2^I}M$ by the cocone $\qsi M_\cha \to \Delta_{2^I}M$ in $\Mod_{\mc X}(2^I)$. Applying $\mc G_{2^I}$ to both sides we get a map
    \[ \mc G_{2^I}(\qsi M) \to \mc G_{2^I}(\Delta_{2^I}M) \simeq \Delta_{2^I}\mc G_*(M). \]
    The above equivalence holds by the fact that $\mc G$ is a continuous functor, in particular, a natural transformation, and thus commutes with inverse images. Hence, we may define the following fibre product in $\sh(2^I)$,
    \[ Y_x \coloneq \mc G_{2^I}(\qsi M) \times_{\Delta_{2^I}\mc G_*(M)} \Delta_{2^I}\set{x}. \]
    $Y_x$ and $X_x,X_{A,x}$ are related by taking stalks: since the stalk functors commute with fibre products and also with $\mc G$, by~\zcref{lem:propertiesofextension} it is easy to see that
    \[ A^*Y_{x} \simeq X_{A,x}. \]
    Thus, more concretely, we have aggregated the components $X_{A,x}$ into the stalks of the same fibre $Y_x$ in $\sh(2^I)$.

    By continuity, $\mc G$ also commutes with restriction functors on clopen subsets, and by (1) in~\zcref{lem:propertiesofextension},
    \[ \mc G_{2^I}(\qsi M_A)|_{\alpha_{A,A}} \simeq \mc G_{\alpha_{A,A}}(\qsi M_A|_{\alpha_{A,A}}) \simeq \mc G_{\alpha_{A,A}}(\Delta_{\alpha_{A,A}} M_A) \simeq \Delta_{\alpha_{A,A}}\mc G_*(M_A). \]
    This shows that 
    \begin{align*}
        (\mc G_{2^I}(\qsi M_A) \times_{\Delta_{2^I}G_*(M)} \Delta_{2^I}\set{x})|_{\alpha_{A,A}}
        &\simeq \Delta_{\alpha_{A,A}}\mc G_{*}(M_A) \times_{\Delta_{\alpha_{A,A}}G_*(M)} \Delta_{\alpha_{A,A}}\set{x} \\
        &\simeq \Delta_{\alpha_{A,A}}(X_{A,x}).
    \end{align*}
    The component $\qsi M_A \to \qsi M$ thus gives us a map $\Delta_{\alpha_{A,A}}X_{A,x} \to Y_x|_{\alpha_{A,A}}$ natural in $A$. By the adjunction, equivalently this is a family of maps indexed by $\mc P_\omega(I)$ as follows,
    \[ s_A \colon X_{A,x} \to Y_x(\alpha_{A,A}). \]
    On the other hand, taking the stalk at $A\in \alpha_{A,A}$ also gives us a family of maps,
    \[ r_A \colon Y_x(\alpha_{A,A}) \to A^*Y_x \simeq X_{A,x}. \]
    By construction of $s_A$, each $s_A$ is a section of $r_A$ with $r_As_A \simeq \id$. Hence, this has realised the diagram $X_{\cha,x}$ as a pointwise retract of the diagram $Y_x(\alpha_{\cha,\cha})$. The colimit of the latter is its stalk at $\infty$,
    \[ \ct_{A\in\mc P_\omega(I)}Y_x(\alpha_{A,A}) \simeq \infty^*Y_x \simeq {*}. \]
    This shows that the colimit $\ct_{A\in\mc P_\omega(I)}X_{A,x} \simeq {*}$, i.e.\ $\iota$ is an equivalence.
\end{proof}

\section{Descent for sheaves preserving filtered colimits}\label{app:acycdescent}

Let $\mc C$ be a small bounded positively coherent category. In this section, we are aiming to proof the equivalence of topoi claimed in \zcref{descentforacyc}, for any $k\in\N$
\[ \sh_{\le k}\cont(\mc C\pro\acyc) \simeq \sh\cont_{+,\le k}(\mc C\pro\acyc). \]
The left hand side denotes $k$-truncated continuous filtered colimit preserving sheaves for the \emph{coherent} topology, and the right hand side $k$-truncated filtered colimit preserving sheaves for the \emph{extensive} topology, both on acyclic objects of the pro-category $\mc C \pro$. The main objective is to show that, under the hypotheses of being $k$-truncated and preservation of filtered colimits, the sheaf condition for the regular topology is satisfied automatically. This is proven at the end of this section in \zcref{lem:filcolregsheaf} and directly implies the claim. To get there, we need to enlarge the site $\mc C \acyc \pro$ to be able to describe effective epimorphisms in $\mc C \acyc \pro$ as cofiltered limits of effective epimorphisms in $\mc C$, which, in general, do not live in $\mc C \acyc \pro$. For that, we rely on results in \citet{stefanich_derived_2023} on the \emph{weak regular topology} on $\mc C \pro$. This Grothendieck topology has the key feature that acyclic objects become honest projective objects. 
We start with recalling the definitions of weak effective epimorphisms and the weak regular topology on $\mc C \pro$ for regular (bounded) categories $\mc C$ as introduced in~\citet[Def.~5.2.3 and Def.~5.2.4]{stefanich_derived_2023}:
\begin{definition}[Weak regular topology]
     Let $\mc C$ be a bounded regular category. A \emph{weak effective epimorphism} in $\mc C \pro$ is a transfinite precomposition of base changes of effective epimorphisms in $\mc C$. A sieve is a covering sieve for the \emph{weak regular topology} on $\mc C \pro$ if and only if it contains a weak effective epimorphism. 
\end{definition}
\begin{definition}[Weak regular topos]
For a bounded regular category $\mc C$, we denote the topos of hypercomplete sheaves on $\mc C \pro$ with respect to the weak regular topology by $\sh_{\text{wr}}\hyp(\mc C \pro)$. Its full subcategory of regular hypercomplete sheaves is denoted by $\mc C \pro^+$.
\end{definition}

\begin{remark}\label{rem:propC+pro}
    As noted in \citet[Rmk.~5.2.7]{stefanich_derived_2023}, $\mc C \pro^+$ contains $\mc C \pro$, as all representable presheaves are hypercomplete and regular. Be aware that the embedding $\mc C \pro\subset \mc C \pro^+$ is not regular as it does not preserve effective epimorphisms. Only weak effective epis in $\mc C \pro$ belong to effective epis in $\mc C \pro^+$.
    Further, $\mc C \pro^+$ is a hypercomplete exact category in the sense of \citet[Def.~4.1.11]{stefanich_derived_2023}.
\end{remark}
\begin{remark}
Note that every weak effective epimorphism is an effective epimorphism as these are closed under base change and cofiltered limits in $\mc C \pro$, see~\citet[Prop.~5.2.2.]{stefanich_derived_2023}. In particular, the weak regular topology is subcanonical as this is already true for the regular topology and the topos $\sh_r\hyp(\mc C\pro)$ is a full sub-topos of $\sh_{\text{wr}}\hyp(\mc C \pro)$.
\end{remark}
%


\begin{lemma}\label{lem:eqwrt}
    The inclusion $\mc C \pro^+ \hookrightarrow \sh_{\text{wr}}\hyp(\mc C \pro)$ induces an equivalence $$\sh\hyp_{\text{r}}(\mc C \pro^+)\xrightarrow{\simeq}\sh_{\text{wr}}\hyp(\mc C \pro),$$ where $\mc C \pro^+$ is equipped with the regular topology.
\end{lemma}
\begin{proof}
    This is \citet[Thm.~4.1.18 (2)]{stefanich_derived_2023} applied to $\mathcal{T}=\sh_{\text{wr}}\hyp(\mc C \pro)$. Note that the requirements are satisfied by \citet[Prop.~3.2.3]{stefanich_derived_2023} and as the weak regular topology is a singleton Grothendieck topology as in \citet[Def.~3.2.1]{stefanich_derived_2023}.
\end{proof}
The following lemma tells us that the subcategory of projective objects in $\mc C \pro^+$ identifies with the category $\mc C \acyc \pro$ of acyclic objects in $\mc C \pro$.
\begin{lemma}\label{rem:enoughprojectives} 
Let $P\in \mc C \pro$. Then $P$ is acyclic in $\mc C \pro$ if and only if $P$ regarded as an object in $\mc C \pro^+$ is projective. Conversely, every projective object in $\mc C \pro^+$ already belongs to $\mc C \pro$.
\end{lemma}

This is already claimed in \citet[Rmk.~5.2.13]{stefanich_derived_2023} where acyclic objects are called \emph{weakly projective}. We give a more detailed argument using the following observation.

\begin{lemma}\label{lem:weakeffsection}
An object in $P\in \mc C \pro$ is acyclic if and only if every weak effective epimorphism $X\rightarrow P$ in $\mc C \pro$ has a section.
\end{lemma}
\begin{proof}
 Let $X\rightarrow P$ be a weak effective epimorphism. By definition, cf.~\citet[Def.~5.2.3]{stefanich_derived_2023}, there exists an ordinal $\lambda$ and a functor $\{\alpha\colon \alpha \leq \lambda\}^{\mathrm{op}}\rightarrow \mc C \pro$ sending each ordinal $\alpha \leq \lambda$ to an object $X_{\alpha}$ in $\mc C \pro$ such that for each ordinal $\alpha < \lambda$ the map $X_{\alpha+1} \rightarrow X_{\alpha}$ is a base change of an effective epimorphism in $\mc C$, 
 $X$ is the cofiltered limit $X=X_{\lambda}=\lt_{\beta < \lambda} X_{\beta}$, and $X_{\lambda}\rightarrow X_0$ recovers the given weak effective epimorphism. Using the cofiltered limit representation of $X$, we can write $\Hom_{\mc C \pro}(P,X)$ as cofiltered limit of all $\Hom_{\mc C \pro}(P, X_{\beta})$ indexed over $\beta < \lambda$. For every $\alpha$, let $Y_{\alpha+1}\rightarrow Y_{\alpha}$ denote an effective epimorphism in $\mc C$, such that $X_{\alpha+1}\rightarrow X_{\alpha}$ is its base change along a given map $X_{\alpha}\rightarrow Y_{\alpha}$. By the assumption on $P$ to be acyclic, every map
 $\Hom_{\mc C \pro}(P,Y_{\alpha+1}) \rightarrow \Hom_{\mc C \pro}(P, Y_{\alpha})$ is an effective epimorphism in $\Ani$. We have given a map $P=X_0\rightarrow Y_0$. Then the above ensures the existence of a map $P\rightarrow Y_1$ such that $P\rightarrow Y_1 \rightarrow Y_0$ is the given map. By the universal property of the base change, the lift $P=X_0\rightarrow Y_1$  induces a map $P\rightarrow X_1$. 
 Continuing this argument for $Y_{\alpha+1}\rightarrow Y_{\alpha}$, in every pullback square
   \[
  \begin{tikzcd}
    X_{\alpha+1} & Y_{\alpha+1} \\
    X_{\alpha} & Y_{\alpha},
    \arrow[from=1-1, to=1-2]
    \arrow[from=1-1, to=2-1]
    \arrow[from=1-2, to=2-2]
    \arrow[from=2-1, to=2-2]
  \end{tikzcd}
  \]
we can first lift the map $P\rightarrow Y_{\alpha}$ given from the previous step to a map $P\rightarrow Y_{\alpha+1}$, and then again use the induced map $P\rightarrow X_{\alpha}$ from the previous step together with the universal property of the pullback to obtain a uniquely determined map $P\rightarrow X_{\alpha+1}$. By this, we
 can successively build a (by the universal property of the limit) uniquely determined map $P\rightarrow \lt_{\beta<\lambda}X_{\beta}=X$. We claim that the composition $P\rightarrow X\rightarrow P$ is the identity, i.e.\ we have created a section of the given weak effective epimorphism $X\rightarrow P$. But this is clear as, by construction, the composition $P\rightarrow X \rightarrow P$ commutes with the identity map $P\rightarrow X_0$. For the reverse direction, let $X\rightarrow Y$ be an effective epimorphism in $C$. We want to show that the induced map $\Hom_{\mc C \pro}(P,X)\rightarrow \Hom_{\mc C \pro}(P,Y)$ then also is an effective epimorphism in $\Ani$, equivalently, its $0$-truncation is a surjection in $\Set$. So let us take a map $P\rightarrow Y$. We consider the base change $X\times_{Y} P\rightarrow P$. Just by definition, this is a weak effective epimorphism (choose the trivial transfinite precomposition) and thus, by assumption, has a section $P\rightarrow X\times_{Y} P$ which then gives a map $P\rightarrow X\times_{Y} P\rightarrow X$. This map provides a preimage of $P\rightarrow Y$ in $\Hom_{\mc C \pro}(P,X)$ and we are done. 
\end{proof}
\begin{proof}[Proof of \zcref{rem:enoughprojectives}]
Let $P\in \mc C \pro$ such that $P$ regarded as an object in $\mc C\pro^+$ is projective. By \zcref{rem:propC+pro}, we have that $\mc C \hookrightarrow \mc C \pro^+$ is regular, i.e.\ every effective epimorphism in $\mc C$ is an effective epimorphism in $\mc C \pro^+$. Thus, by projectivity of $P$, restriction of the left exact functor $\mc C \pro^+\rightarrow \Ani$ represented by $P$ to $\mc C$ preserves effective epimorphisms and thus is regular. This shows that $P$ is acyclic in $\mc C$. For the reverse, recall that every weak effective epimorphism in $\mc C \pro$ is an effective epimorphism in $\mc C \pro^+$. It remains to show that every effective epimorphism $X\rightarrow P\in \mc C \pro^+$ has a section. A $X$ is a regular sheaf on $\mc C \pro^+$, it admits an effective epimorphism $X'\rightarrow X$ where $X'$ belongs to $\mc C \pro$ by \citet[Rmk.~3.1.4]{stefanich_derived_2023}. Thus, we have an effective epimorphism $X'\rightarrow X \rightarrow P$ in $\mc C \pro^+$. Under the Yoneda embedding, this corresponds to a weak effective epimorphism $X'\rightarrow P$ in $\mc C \pro$, cf.~\citet[Lem.~6.2.2.16]{lurie2009higher}. By assumption and \zcref{lem:weakeffsection}, it has a section $P\rightarrow X'$. This provides us with a section $P\rightarrow X$ in $\mc C \pro^+$ of $X\rightarrow P$.
\end{proof}
\begin{remark}\label{rem:enoughproj}
In the previous proof, we used that every object in $\mc C \pro^+$ admits and effective epimorphism by an object in $\mc C \pro$. Indeed, every object in $\mc C \pro^+$ receives an effective epimorphism from an object in $\mc C \acyc \pro$ and, in particular, admits a hypercovering by objects in $\mc C \acyc \pro$, see \citet[Lem.~5.3.3]{stefanich_derived_2023}.   
\end{remark}
\begin{corollary}\label{cor:finiteproductpres}
 For a regular
 bounded category, restriction of sites induces an equivalence of topoi
$$\Fun(\mc C \acyc \pro, \Ani)\xrightarrow{\simeq}\sh_r\hyp(\mc C \pro^+).$$
\end{corollary}
\begin{proof}
    By \zcref{rem:enoughprojectives} and \zcref{rem:enoughproj}, $\mc C \pro^+$ has enough projectives given by $\mc C \acyc \pro$ and they form a subsite for the regular topology on $\mc C \pro^+$ as they cover every object in $\mc C \pro^+$ by a single effective epimorphism in $\mc C\pro^+$. Thus, by~\citet[Cor.~A.7]{Aoki_2023}, the inclusion of sites $\mc C\pro\acyc \subset \mc C \pro^+$, where $\mc C\pro\acyc$ now is equipped with the topology $J$ restricted from the regular topology on $\mc C\pro^+$, induces an equivalence on hypercomplete topoi
    $$\sh\hyp(\mc C \pro \acyc;J)\xrightarrow{\simeq} \sh_r\hyp(\mc C \pro^+).$$ 
    However, by~\zcref{lem:weakeffsection}, acyclic objects are projective in $\mc C\pro^+$. Hence, every $J$-covering sieve on $\mc C\pro\acyc$ contains the identity, so it coincides with the maximal sieve. This implies that $\sh\hyp(\mc C \pro \acyc,J) \simeq \Fun(\mc C \pro \acyc, \Ani)$ is given by the functor category.
\end{proof}
\begin{remark}
 Be aware that the topologies $J$ and $J'$ on $\mc C \pro \acyc$ obtained by restricting the regular topology on $\mc C \pro^+$ or $\mc C \pro$, respectively, are not the same. In particular, $\mc C \pro \acyc$ provides enough projective objects for $\mc C \pro \acyc$ but not for $\mc C \pro$, and $\sh\hyp(\mc C\pro\acyc;J)=\sh_r\hyp(\mc C \pro^+)$ contains $\sh\hyp(\mc C \pro\acyc;J')=\sh_r\hyp(\mc C \pro)$ as a full sub-topos by what we have seen earlier.
\end{remark}

The following lemma justifies, why we consider Postnikov complete sheaves. 

\begin{lemma}\label{lem:filcolextension}
    Let $\mc C$ be a regular bounded category and $F \colon (\mc C\pro\acyc)\op \to \Ani_{\le k}$ a truncated filtered colimit preserving presheaf for some $k\in \N$. Then its extension $\widetilde{F}$ to $\mc C \pro^+$, under the equivalence in~\zcref{cor:finiteproductpres}, preserves filtered colimits in $\mc C \pro$.
\end{lemma}
\begin{proof}
By \zcref{cor:finiteproductpres}, every presheaf $F$ on $\mc C \acyc \pro$ extends to a hypercomplete sheaf $\widetilde{F}$ on $\mc C \pro^+$ with respect to the regular topology, i.e.\ $\widetilde{F}$ satisfies descent with respect to regular hypercoverings in $\mc C \pro^+$. Let $Y\in \mc C \pro$ be given as a cofiltered limit $Y=\lt_{i \in I} Y_i$. We are aiming to show that $\widetilde{F}(Y)=\ct_{i \in I^{\op}}\widetilde{F}(Y_i)$. 
We apply a similar argument as in \citet[Lem.~5.3.7]{stefanich_derived_2023}: By \citet[Lem.~5.3.6]{stefanich_derived_2023}, we may inductively construct a semi-simplicial hypercover $P_{i,\cha}$ of $Y_i$ in $\Fun(I,\mc C \pro^+)$ such that $P_{i,n}\in \mc C \acyc \pro$ for all $i$ and all $n$. As $\mc C \pro^+$ is hypercomplete, we have $|P_{i,\cha}|=Y_i$. Moreover, let $P_{\cha}=\lt_{i \in I} P_{i,\cha}$, which is again acyclic by \citet[Rmk.~5.2.12]{stefanich_derived_2023}. By \citet[Prop.~5.2.1]{stefanich_derived_2023}, it then is $Y=|P_{\cha}|$. Using the sheaf property of $\widetilde{F}$ and the assumption on $F$ to preserve filtered colimits, we get
$$\widetilde{F}(Y)=\Tot \widetilde{F}(P_{i,\cha})= \Tot F(P_{\cha})=\Tot \ct_{i \in I\op} F(P_{i,\cha}).$$
Since $F$ is truncated, $F(P_{i,n})$ belongs to $\Ani_{\leq k}$ for all $i$ and all $n$. We can use that filtered colimits commute with totalisations in $\Ani_{\leq k}$ as here the totalisation becomes a finite limit. We obtain
$$\widetilde{F}(Y)=\Tot \ct_{i \in I\op} F(P_{i,\cha})=\ct_{i \in I^{\op}} \Tot \widetilde{F}(P_{i,\cha})=\ct_{i \in I^{\op}}\widetilde{F}(Y_i),$$ which finishes the proof.
\end{proof}

It remains to show that every truncated filtered colimit preserving presheaf on $\mc C \acyc \pro$ already lies in the sub-topos $\sh\hyp(\mc C \pro\acyc;J')=\sh\hyp_r(\mc C \pro)\subseteq \sh_{wr}\hyp (\mc C \pro)\simeq\Fun(\mc C\pro \acyc, \Ani)$. 
\begin{lemma}\label{lem:filcolregsheaf}
    For any bounded regular category $\mc C$ and $k\in \N$, a filtered colimit preserving presheaf $F \colon (\mc C\pro\acyc)\op \to \Ani_{\le k}$ extends on $\mc C \pro$ to a sheaf for the regular topology.
\end{lemma}
\begin{proof}
    Let $\widetilde{F}$ denote the extension of $F$ to $\mc C \pro^+$. Then $F$ is a ($k$-truncated) sheaf for the regular topology on $\mc C \pro$ iff for any effective epi $q \colon \Psi \surj \Phi$ in $\mc C\pro\acyc$, the following diagram, where the right hand side continues up to the $k+2$-folded fibre product, has $F\Phi$ as a limit (cf.~\citet[Prop.~3.2.4]{stefanich_derived_2023}):
    \[
    \begin{tikzcd}
        F\Phi \ar[r] & F\Psi \ar[r, shift left] \ar[r, shift right] & F(\Psi \times_\Phi \Psi) \ar[r, shift left = 1.5] \ar[r, shift right = 1.5] \ar[r] & \cdots 
    \end{tikzcd}
    \]
    By~\zcref{proregular}, the effective epi $q$ can be written as a cofiltered limit of effective epis in $\mc C$, thus we may assume $q \simeq \lt_{i\in I}\set{q_i \colon \p_i \surj \f_i}$. We then have the following diagram,
    \[
    \begin{tikzcd}
        \ct_{i\in I}\widetilde{F}\f_i \ar[r] \ar[d, "\simeq"{description}] & \ct_{i\in I}\widetilde{F}\p_i \ar[d, "\simeq"{description}] \ar[r, shift left] \ar[r, shift right] & \ct_{i\in I}\widetilde{F}(\p_i \times_{\f_i} \p_i) \ar[d, "\simeq"{description}] \ar[r, shift left = 1.5] \ar[r, shift right = 1.5] \ar[r] & \cdots \ar[d, "\simeq"{description}] \\
        F\Phi \ar[r] & F\Psi \ar[r, shift left] \ar[r, shift right] & F(\Psi \times_\Phi \Psi) \ar[r, shift left = 1.5] \ar[r, shift right = 1.5] \ar[r] & \cdots 
    \end{tikzcd}
    \]
    The vertical maps are equivalences as $\widetilde{F}$ preserves filtered colimits in $\mc C \pro$ by \zcref{lem:filcolextension}. 
    Hence, it suffices to show that the upper row of the diagram admits  $F\Phi$ as a limit. As filtered colimits commute with finite limits in $\Ani_{\leq k}$, equivalently, we can show that $F\Phi$ is the filtered colimit over $I$ of the limits of the corresponding diagrams
    \begin{equation}\label{limitdiagram}
    \begin{tikzcd}
        \widetilde{F}\f_i \ar[r] & \widetilde{F}\p_i\ar[r, shift left] \ar[r, shift right] & \widetilde{F}(\p_i \times_{\f_i} \p_i) \ar[r, shift left = 1.5] \ar[r, shift right = 1.5] \ar[r] & \cdots 
    \end{tikzcd}
    \end{equation}
    To do so, we use the defining property of acyclic objects: Every effective epi $q_i\colon \p_i \twoheadrightarrow \f_i$ induces a surjection $\Hom_{C\pro}(\Phi,\p_i) \twoheadrightarrow \Hom_{C\pro}(\Phi,\f_i)$. Therefore, the projection map $\Phi \rightarrow \f_i$ has a preimage $\Phi \rightarrow \p_i$ in $\Hom_{C\pro}(\Phi,\p_i)$. This produces a commutative diagram
\begin{equation}\label{bigcommutativediagram}
    \begin{tikzcd}
        \widetilde{F}\f_i \ar[r] \ar[d]& \widetilde{F}\p_i\ar[r, shift left] \ar[r, shift right] \ar[dl] 
        & \widetilde{F}(\p_i \times_{\f_i} \p_i) \ar[r, shift left = 1.5] \ar[r, shift right = 1.5] \ar[r] 
        & \cdots \\
       F\Phi 
    \end{tikzcd}
\end{equation}
For every $i\in I$, let $\widetilde{F}_i$ denote the limit of~(\ref{limitdiagram}). The universal property of the limit induces a unique map $\widetilde{F}\f_i\rightarrow \widetilde{F}_i$.
Moreover, precomposition with the projection map $\widetilde{F}_i \rightarrow \widetilde{F}\p_i $ gives a map $\widetilde{F}_i\rightarrow F\Phi$. 
In other words, for every $i\in I$, we obtain a commutative triangle
\begin{equation}\label{commutativetraingles}
  \begin{tikzcd}
     \widetilde{F}\f_i\ar[r] \ar[dr] & \widetilde{F}_i \ar[d]\\
    & F\Phi, 
  \end{tikzcd}
    \end{equation}
and all of these are compatible with each other under the induced maps indexed by $I$. The statement finally follows by the universal property of colimits and as $F\Phi=\ct_{i\in I} \widetilde{F}\f_i$. Indeed, we have maps $\widetilde{F}\f_i \rightarrow \ct_{i \in I} \widetilde{F}_i$ and a unique map $\ct_{i \in I} \widetilde{F}_i\rightarrow F\Phi$ such that all relevant diagrams commute. This already determines $\ct_{i \in I} \widetilde{F}_i\simeq F\Phi$ and we are done.
\end{proof}

\bibliographystyle{plainnat}
\bibliography{mybib}

\end{document}